\documentclass[3p, times, authoryear]{elsarticle}

\usepackage[utf8]{inputenc}
\usepackage{amssymb}
\usepackage{amsmath}
\usepackage{amsthm}
\usepackage{graphicx}
\usepackage{color}
\usepackage[colorlinks=true,linkcolor=blue,citecolor=blue,pdfborder={0 0 0}]{hyperref}
\usepackage{bm}
\usepackage{calrsfs}
\usepackage{float}
\usepackage{verbatim}
\usepackage{accents}
\usepackage{enumitem}
\setitemize{noitemsep,topsep=0pt,parsep=0pt,partopsep=0pt}

\newcommand{\N}{\mathbb{N}}
\newcommand{\R}{\mathbb{R}}
\newcommand{\Bc}{\mathcal{B}}

\newcommand{\Gc}{\mathcal{G}}
\newcommand{\Xc}{\mathcal{X}}
\newcommand{\Lc}{\mathcal{L}}
\newcommand{\Wc}{\mathcal{W}}
\newcommand{\Uc}{\mathcal{U}}
\newcommand{\Bb}{\mathbb{B}}
\newcommand{\Cb}{\mathbb{C}}
\newcommand{\Eb}{\mathbb{E}}
\newcommand{\Ex}{\mathbb{E}}
\newcommand{\Var}{\operatorname{Var}}
\renewcommand{\Pr}{\mathbb{P}}
\newcommand{\ip}[1]{\lfloor #1 \rfloor}
\newcommand{\dd}{\mathrm{d}}
\newcommand{\1}{\mathbf{1}}

\newcommand{\Cov}{\operatorname{Cov}}
\newcommand{\Gn}{\Gc^{(n)}}
\newcommand{\Bn}{\Bc^{(n)}}
\newcommand{\tildeGn}{\tilde{\mathcal{G}}^{(n)}}
\newcommand{\sss}[1]{\scriptscriptstyle{#1}}

\newcommand{\Cn}{C_n} 
\newcommand{\Cnbeta}{\Cn^\beta} 
\newcommand{\Cbn}{\mathbb{C}_n} 
\newcommand{\CnDnGn}{C_n^{\sss D_n, \Gn}}
\newcommand{\barCnDnGn}{\bar C_n^{\sss D_n, \Gn}} 
\newcommand{\CnPiGn}{C_n^{\sss \Pi, \Gn}}
\newcommand{\CbnDnGn}{\Cbn^{\sss D_n,\Gn}} 
\newcommand{\CnDnBin}{\Cn^{\sss D_n,\Bn}} 
\newcommand{\CnDnBB}{\Cn^{\sss D_n,\Bn_\rho}} 
\newcommand{\CnDnBBf}{\Cn^{\sss D_n,\Bn_4}} 

\newcommand{\Ltc}{\Lc}
\newcommand{\Utc}{\Uc}

\newcommand{\Dth}{D_{\theta_n}}

\newcommand{\CnbetaBB}{C_n^{\sss \Cnbeta,\Bn_4}} 
\newcommand{\CnDthBB}{C_n^{\sss{\Dth,\Bn_\rho}}} 
\newcommand{\CnDthBBf}{C_n^{\sss \Dth,\Bn_4}} 
\newcommand{\CnNBB}{C_n^{\sss{\hat N,\Bn_4}}} 
\newcommand{\CntBB}{C_n^{\sss{\hat t_4,\Bn_4}}} 

\newcommand{\hCn}{\hat C_n} 
\newcommand{\CnPiBin}{C_n^{\sss \Pi,\Bn}} 
\newcommand{\CnPiBB}{C_n^{\sss \Pi,\Bn_4}} 
\newcommand{\CnCBin}{C_n^{\sss C,\Bn}} 
\newcommand{\CnCBB}{C_n^{\sss C,\Bn_4}} 

\theoremstyle{plain}
\newtheorem{prop}{Proposition}[section]
\newtheorem{thm}[prop]{Theorem}
\newtheorem{cor}[prop]{Corollary}
\newtheorem{lem}[prop]{Lemma}

\theoremstyle{definition}
\newtheorem{defn}[prop]{Definition}
\newtheorem{cond}[prop]{Condition}
\newtheorem{algo}[prop]{Algorithm}

\theoremstyle{remark}
\newtheorem{remark}[prop]{Remark}
\newtheorem{example}[prop]{Example}

\allowdisplaybreaks

\makeatletter
\def\ps@pprintTitle{%
  \let\@oddhead\@empty
  \let\@evenhead\@empty
  \def\@oddfoot{}%
  \let\@evenfoot\@oddfoot
}
\makeatother

\begin{document}

\begin{frontmatter}

\title{Tail-dependent smooth empirical copulas\tnoteref{t1}}
\tnotetext[t1]{Some of the results of this paper were presented at the 33rd Annual Meeting of the Royal Statistical Society of Belgium (Antwerp, 19--20 November 2026) and at the 20th International Joint Conference CFE-CMStatistics 2026 (Berlin, 12--14 December 2026).}

\author[1]{Ivan Kojadinovic}
\author[2]{Tommaso Martini\corref{cor1}}
\ead{tommaso.martini@uclouvain.be}

\cortext[cor1]{Corresponding author}

\address[1]{CNRS / Universit\'e de Pau et des Pays de l'Adour / E2S UPPA, Laboratoire de math\'ematiques et applications -- IPRA, UMR 5142, B.P. 1155, 64013 Pau Cedex, France.}

\address[2]{Institut de Statistique, Biostatistique et Sciences Actuarielles (ISBA), UCLouvain, Voie du Roman Pays~20, 1348 Ottignies-Louvain-la-Neuve, Belgium.}

\begin{abstract}
Accounting for joint tail dependence is crucial in risk estimation. Yet widely used smooth nonparametric rank-based copula estimators have vanishing multivariate tail dependence at every fixed sample size. Starting from this observation, we propose an alternative approach to the construction of smooth empirical copulas. After connecting the resulting class of rank-based estimators to existing work, we derive their lower and upper tail copulas. The results show that suitably chosen ingredients yield tail dependent smooth estimators that remain first-order asymptotically equivalent to the empirical copula. We then focus on a subclass and discuss how to improve its finite-sample performance. Our bivariate and trivariate numerical experiments suggest that adequate choices provide possibly tail dependent smooth empirical copulas that are more accurate than existing (tail independent) rank-based competitors, while being of the same computational complexity as the well-known empirical beta copula. A short financial data illustration highlights differences in estimated tail behavior.
\end{abstract}


\end{frontmatter}

\setcounter{tocdepth}{2}
\tableofcontents

\section{Introduction}

For some $d \geq 2$, let $\bm X=(X_1,\dots,X_d)$ be a $d$-dimensional random vector with distribution function (d.f.) $F$ whose univariate margins $F_1,\dots,F_d$ are continuous. As a consequence of the work of \citet{Skl59}, the d.f.\ $F$ can be represented as
$$
F(\bm x) = C\bigl( F_1(x_1),\dots,F_d(x_d) \bigr), \qquad \bm x=(x_1,\dots,x_d) \in \R^d,
$$
in terms of a unique copula $C$ (merely the restriction to $[0,1]^d$ of a $d$-dimensional d.f.\ with standard uniform margins). As we continue, we assume that we have at hand $n$ independent copies $\bm X_1, \dots, \bm X_n$ of $\bm X$ which we gather in the random vector $\Xc_n := (\bm X_1,\dots,\bm X_n)$. We shall refer to $\Xc_n$ as ``the data'' as we continue.

A classical nonparametric rank-based estimator of $C$ is the empirical copula initially studied in \citet{Rus76}. A well-known smooth analog that is a genuine copula is the empirical beta copula proposed in \citet{SegSibTsu17}. To show that the latter is first-order asymptotically equivalent to the empirical copula under suitable regularity conditions, \citet{SegSibTsu17} expressed the empirical beta copula as a particular expectation of the empirical copula. By considering expectations with respect to more general ``smoothing distributions'', \citet{KojYi24} recently extended this construction to obtain a general class of smooth, possibly data-adaptive rank-based copula estimators. A first aim of this work is to adopt an alternative perspective on the construction of smooth empirical copulas. Specifically, starting from the expression of the empirical beta copula, we focus on smooth estimators constructed by replacing the underlying family of univariate beta d.f.s by a more general family of univariate d.f.s $\Gn$, and the underlying independence copula by a possibly data-adaptive copula $D_n$. As we show, the resulting rank-based copula estimators, denoted by $\CnDnGn$ in the sequel, constitute a subclass of the data-adaptive estimators studied in \citet{KojYi24}. One advantage of our new perspective is that an estimator $\CnDnGn$ directly appears as an equally weighted mixture of multivariate d.f.s. This viewpoint also reveals interesting connections with the distorted mix method of \citet{LiYueYan14} and with the composite Bernstein constructions of \citet{YanCheWanWan15} and \citet{XieFanYanBu22} when the underlying family of univariate d.f.s $\Gn$ coincides with the one appearing in the expression of the empirical beta copula. 

In many applications involving the estimation of risk measures, the behavior of a copula estimator in its joint tails is crucial \citep[see, e.g.,][]{DieEliMar12,Wut03,MaiEmb13}. Indeed, two copula estimators that are very similar over most of the unit cube can exhibit markedly different joint extremes and therefore lead to very different risk measure estimates. To the best of our knowledge, the most commonly used nonparametric rank-based copula estimators exhibit vanishing asymptotic tail dependence. This is for instance well-documented for Bernstein-based smooth copula estimators \citep[see, e.g.,][]{SanSat04,DieEliMar12,YanCheWanWan15}. A second aim of this work is to understand how the ingredients $\Gn$ and $D_n$ involved in the construction of the aforementioned estimator $\CnDnGn$ affect its tail behavior. Interestingly enough, related investigations appear outside of an estimation context in \citet[Proposition~2]{LiYueYan14} for distorted-mix copulas and in \citet[Theorem~2.2]{YanCheWanWan15} for bivariate composite Bernstein copulas with equal polynomial degrees. 

The main theoretical contribution of this work is the derivation of the lower and upper tail copulas of an estimator $\CnDnGn$ at every fixed sample size under mild conditions on the univariate d.f.s in $\Gn$. The resulting formulas emphasize the role of the tail copula of $D_n$ and of the properties of the univariate d.f.s in $\Gn$. The upper tail results follow from the lower tail theory through the survival copula of the estimator. Furthermore, the obtained formulas immediately yield the tail dependence coefficients of all margins of $\CnDnGn$. With the aim of making our results of practical use, we next specialize them to two instances of $\CnDnGn$. These instances are obtained by considering for $\Gn$ either the family of univariate d.f.s appearing in the expression of the empirical beta copula or its extension based on the beta-binomial construction considered by \citet{KojYi24}. In the first case, we obtain a $d$-dimensional estimator-level counterpart of the bivariate calculation of \citet{YanCheWanWan15} which confirms that the empirical beta copula has no nontrivial lower or upper tail dependence.

Importantly, in terms of first-order asymptotics, estimators of the form $\CnDnGn$ remain equivalent to the empirical copula under suitable conditions on $\Gn$, irrespective of the choice of $D_n$. This contrasts with their finite-sample performance and tail behavior, both of which depend directly on $D_n$. Indeed, as already hinted at, a suitable choice of $D_n$ can inject tail dependence into a smooth estimator $\CnDnGn$. Furthermore, the numerical findings of \citet{YanCheWanWan15} and \citet{KojYi24} transposed to our context suggest that the accuracy of $\CnDnGn$ is improved when $D_n$ is close to the data-generating copula. This motivated us to consider instances of $\CnDnGn$ in which $D_n$ is a parametric copula fitted to the data $\Xc_n$. Combined with the aforementioned choice for $\Gn$ based on the beta-binomial construction considered by \citet{KojYi24}, this leads to substantially faster alternatives to the data-adaptive estimator put forward in \citet{KojYi24}, while allowing nontrivial finite-sample tail dependence through the choice of the parametric family. As a proof of concept, we considered fitted normal and $t$ $d$-dimensional copulas. Although these two choices induce markedly different tail behavior, they yield nearly indistinguishable integrated mean squared errors in our experiments. Across all considered scenarios, both proposed estimators outperform the empirical beta copula and the data-adaptive estimator suggested in \citet{KojYi24}. Finally, a small financial data illustration further demonstrates how the choice of $D_n$ can substantially affect the tail behavior of $\CnDnGn$.

The remainder of this paper is organized as follows. Section~\ref{sec:smooth} introduces an alternative approach to the construction of smooth empirical copulas and connects the resulting class of estimators to existing work. Section~\ref{sec:tc} derives their lower and upper tail copulas and provides specialized results for two selected subclasses of estimators. Section~\ref{sec:num} discusses how to choose the remaining ingredients of the selected smooth empirical copulas and reports numerical experiments as well as a real data illustration. Section~\ref{sec:concl} concludes.

All proofs are deferred to a sequence of appendices. The following notational conventions are used in the sequel. Vectors are denoted in bold. A subscript $n$ (as for instance in $D_n$) indicates that the corresponding quantity depends on the data $\Xc_n$. A superscript $(n)$ (as for instance in $\Gn$) indicates that the corresponding quantity depends only on the size $n$ of the data $\Xc_n$.

\section{An alternative smooth empirical copula construction}\label{sec:smooth}

\subsection{Motivation, definition and first properties}

For every positive integer $m$, write $[m] := \{1,\dots,m\}$. For every $j \in [d]$, let $F_{n,j}$ denote the empirical d.f.\ computed from the $j$th component sample $X_{1j},\dots,X_{nj}$ of $\Xc_n$. Then, $R_{n,ij} := nF_{n,j}(X_{ij})$ is the rank of $X_{ij}$ among $X_{1j},\dots,X_{nj}$ for every $i \in [n]$. Since $F_1, \dots, F_d$ are continuous and $\bm X_1,\dots,\bm X_n$ are independent copies of $\bm X$, there are no ties in any of the component samples of $\Xc_n$ with probability one. Consequently, for any $j \in [d]$, the ranks $R_{n,1j},\dots,R_{n,nj}$ form a permutation of $[n]$ almost surely.

Following~\cite{Rus76}, the empirical copula of $\Xc_n$ is classically defined by 
\begin{equation}
  \label{eq:ec}
  \Cn(\bm u) := \frac1n \sum_{i=1}^n \prod_{j=1}^d \1\left(\frac{R_{n,ij}}{n} \le u_j \right), \qquad \bm u \in [0,1]^d.
\end{equation}
A well-known smooth version of the empirical copula is the empirical beta copula proposed in \cite{SegSibTsu17} and defined by
\begin{equation}
\label{eq:ebc}
\Cnbeta(\bm{u}) := \frac{1}{n} \sum_{i=1}^n \prod_{j=1}^d F^{(n)}_{R_{n,ij}}(u_j), \qquad \bm u = (u_1,\dots,u_d) \in [0,1]^d,
\end{equation}
where, for any $r \in [n]$, $F^{(n)}_{r}$ denotes the d.f.\ of the beta distribution with shape parameters $\alpha = r$ and $\beta = n+1-r$.

In the rest of this work, given $u \in [0,1]$ and $j \in [d]$, $\bm u^{(j)}$ will denote the vector of $[0,1]^d$ whose $j$th component is equal to $u$ and whose remaining components are equal to 1. Then, for any $u \in [0,1]$ and $j \in [d]$,
$$
\Cn(\bm u^{(j)}) = \frac1n \sum_{i=1}^n \1\left(\frac{R_{n,ij}}{n} \le u \right) = \frac1n \sum_{r=1}^n \1\left(\frac{r}{n} \le u \right) = \frac{\ip{n u}}{n}
$$
and
\begin{equation}
  \label{eq:marg:ebc}
  \Cnbeta(\bm u^{(j)}) = \frac1n \sum_{i=1}^n F^{(n)}_{R_{n,ij}}(u) = \frac1n \sum_{r=1}^n F^{(n)}_r(u)  = u,
\end{equation}
showing that the empirical beta copula has standard uniform margins (and is thus a copula) unlike the empirical copula.

Note that both estimators are particular instances of the estimator 
\begin{equation}
  \label{eq:CnPiGn}
  \CnPiGn(\bm u) := \frac1n \sum_{i=1}^n \prod_{j=1}^d G_{R_{n,ij}}^{(n)}(u_j) = \frac1n \sum_{i=1}^n \Pi \left( G_{R_{n,i1}}^{(n)}(u_1), \dots, G_{R_{n,id}}^{(n)}(u_d) \right), \qquad \bm u \in [0,1]^d,
\end{equation}
where $\Gn := \big( G_r^{(n)} \big)_{r \in [n]}$ is a family of univariate d.f.s and $\Pi$ is the so-called $d$-dimensional independence copula. Indeed, to recover the empirical copula, it suffices to define, for any $r \in [n]$, 
\begin{equation}
  \label{eq:Dirac}
  G_r^{(n)}(u) := \1\left( \frac{r}{n} \leq u \right), 
  \qquad u \in [0,1],
\end{equation}
that is, in this case, $G_r^{(n)}$ is the univariate d.f.\ corresponding to a Dirac mass at $r/n$. Similarly, to recover the empirical beta copula, it suffices to define, for any $r \in [n]$, 
\begin{equation*}
  G_r^{(n)}(u) := F^{(n)}_{r}(u),  \qquad u \in [0,1].
\end{equation*}
The empirical beta copula can thus be seen as obtained by replacing specific step functions in the expression of the empirical copula by certain continuous d.f.s. As we continue, the notion of support for a univariate d.f.\ refers to the support of the underlying distribution. Note that in the two cases above $\Gn$ satisfies the following condition.

\begin{cond}[Marginal support and order condition]
  \label{cond:marg}
  The family of univariate d.f.s $\Gn = \big( G_r^{(n)} \big)_{r \in [n]}$ is such that, for any $r \in [n]$, the support of $G_r^{(n)}$ is included in $[0,1]$, and, for any $u \in [0,1]$,
  $$
  1 \ge G_1^{(n)}(u) \ge \dots \ge G_{n}^{(n)}(u) \ge 0.
  $$
\end{cond}

In this work, we study estimators generalizing those in~\eqref{eq:CnPiGn} and of the form: 
\begin{equation}
  \label{eq:CnDnGn}
  \CnDnGn(\bm u) :=  \frac1n \sum_{i=1}^n D_n\left(G_{R_{n,i1}}^{(n)}(u_1), \dots, G_{R_{n,id}}^{(n)}(u_d) \right), \qquad \bm u\in[0,1]^d,
\end{equation}
where $D_n$ is a copula (possibly depending on $\Xc_n$) and such that the family of univariate d.f.s $\Gn$ satisfies Condition~\ref{cond:marg}.

\begin{remark}
In the rest of the paper, all statements involving quantities depending on $D_n$ such as $\CnDnGn$ are understood conditionally on the data $\Xc_n$ and hold with probability~1. To lighten the exposition, we shall not repeat this qualification further.
\end{remark}

It is important to notice that estimators of the form~\eqref{eq:CnDnGn} are restrictions to $[0,1]^d$ of $d$-dimensional d.f.s (even when Condition~\ref{cond:marg} is not satisfied). The following result is proven in~\ref{proofs:smooth}.

\begin{prop}[$\CnDnGn$ is a mixture]
  \label{prop:mixture}
  For any $i \in \{1, \dots, n\}$, the function $H_{n,i}$ from $[0,1]^d$ to $[0,1]$ defined by
  \begin{equation}
    \label{eq:Hni}
    H_{n,i}(\bm u) := D_n\left(G_{R_{n,i1}}^{(n)}(u_1),\dots,G_{R_{n,id}}^{(n)}(u_d) \right), \qquad \bm u\in[0,1]^d,
  \end{equation}
  is the restriction to $[0,1]^d$ of a $d$-dimensional d.f. As a consequence, $\CnDnGn$ in~\eqref{eq:CnDnGn} can be simply rewritten as
  \begin{equation}
    \label{eq:mixture}
    \CnDnGn = \frac1n\sum_{i=1}^n H_{n,i}
  \end{equation}
  and it is the restriction to $[0,1]^d$ of a $d$-dimensional d.f.
\end{prop}

Although estimators of the form~\eqref{eq:CnDnGn} are restrictions to $[0,1]^d$ of $d$-dimensional d.f.s, they are not necessarily copulas since they do not necessarily have standard uniform univariate margins. In that respect, it is easy to see that, under Condition~\ref{cond:marg}, $G_r^{(n)}(1) = 1$ for all $r \in [n]$, so that, for any $u \in [0,1]$ and $j \in [d]$,
$$
\CnDnGn(\bm u^{(j)}) = \frac1n \sum_{i=1}^n G^{(n)}_{R_{n,ij}}(u) = \frac1n \sum_{r=1}^n G^{(n)}_r(u).
$$
By analogy with~\eqref{eq:marg:ebc}, to guarantee that $\CnDnGn$ is a copula, it is then natural to impose that the family of univariate d.f.s $\Gn$ satisfies the following condition.

\begin{cond}[Uniform margins condition]
  \label{cond:unif}
  The family of univariate d.f.s $\Gn = \big(G_r^{(n)}\big)_{r \in [n]}$ is such that, for any $u \in [0,1]$,
  \begin{equation}
    \label{eq:unif}
    \frac1n \sum_{r=1}^n G^{(n)}_r(u) = u.
  \end{equation}
\end{cond}

\begin{remark}[Link with previous constructions]\label{rem:previous-constructions}
Up to the potentially data-dependent copula $D_n$, the estimator in~\eqref{eq:CnDnGn} can be viewed as a particular distorted-mix copula in the sense of the distorted mix method of \citet[Section~2.1]{LiYueYan14}. Indeed, with their notation, by taking $m = n$, $\alpha_i = 1/n$, all component copulas equal to $D_n$, and $D_{ij} = G_{R_{n,ij}}^{(n)}$, $i\in[n]$, $j\in[d]$, we recover~\eqref{eq:CnDnGn} from their Eq.~(1). Moreover, our Condition~\ref{cond:unif} is the analog of their Assumption~A. Their focus, however, is different as they do not consider the construction of an estimator with their method.
\end{remark}

We then have the following immediate consequence of Proposition~\ref{prop:mixture}.

\begin{cor}[$\CnDnGn$ is a genuine copula]
  \label{cor:copula}
  Let $\Gn = \big(G_r^{(n)}\big)_{r \in [n]}$ be a family of univariate d.f.s satisfying Conditions~\ref{cond:marg} and~\ref{cond:unif}. Then, the estimator $\CnDnGn$ in~\eqref{eq:CnDnGn} is a genuine copula.
\end{cor}

As shown in the next proposition proven in~\ref{proofs:smooth}, Conditions~\ref{cond:marg} and~\ref{cond:unif} also imply that the d.f.s in $\Gn$ are necessarily continuous.

\begin{prop}[The $G_r^{(n)}$ are continuous d.f.s]
  \label{prop:cont}
  Let $\Gn = \big(G_r^{(n)}\big)_{r \in [n]}$ be a family of univariate d.f.s satisfying Conditions~\ref{cond:marg} and~\ref{cond:unif}. Then, for any $r \in [n]$, $G_r^{(n)}$ is a continuous d.f.
\end{prop}

The following result is then an immediate consequence of the previous proposition, the work of \cite{Skl59} \citep[see, e.g.,][Theorem 2.3.1]{HofKojMaeYan18} and Proposition~\ref{prop:mixture}.

\begin{cor}[$\CnDnGn$ is a mixture of continuous d.f.s]
   Let $\Gn = \big(G_r^{(n)}\big)_{r \in [n]}$ be a family of univariate d.f.s satisfying Conditions~\ref{cond:marg} and~\ref{cond:unif}. Then, the $H_{n,i}$ in~\eqref{eq:Hni} are continuous $d$-dimensional d.f.s and $\CnDnGn$ in~\eqref{eq:CnDnGn} is a mixture of $n$ continuous $d$-dimensional d.f.s as per~\eqref{eq:mixture}.
 \end{cor}
 
\subsection{Smoothing interpretation of the univariate d.f.s}
\label{sec:univ:smooth}

Let $\Gn$ be a family of univariate d.f.s satisfying Conditions~\ref{cond:marg} and~\ref{cond:unif}. Interestingly enough, these d.f.s can be interpreted as resulting from a smoothing of the step functions arising in the definition of the empirical copula in~\eqref{eq:ec}. To see this, first define, for any $u \in [0,1]$, 
\begin{equation}
  \label{eq:pin}
  \begin{split}
    p_{0}^{(n)}(u) &:=1 - G_{1}^{(n)}(u), \\
    p_{i}^{(n)}(u) &:= G_{i}^{(n)}(u) - G_{i+1}^{(n)}(u), \qquad i \in [n-1], \\
    p_{n}^{(n)}(u) &:= G_{n}^{(n)}(u).
  \end{split}
\end{equation}
Next observe that, for any $u \in [0,1]$, $\sum_{i=0}^n p_{i}^{(n)}(u) = 1$ with $p_{i}^{(n)}(u) \geq 0$, $i \in \{0,\dots,n\}$, and notice that
\begin{equation}
  \label{eq:unif:2}
  \frac1n \sum_{r=1}^n G^{(n)}_r(u) = \sum_{i=0}^n \frac i n p_{i}^{(n)}(u).
\end{equation}
As a consequence, Condition~\ref{cond:unif} could be rewritten in terms of the expectations of certain discrete distributions on $\{0,1/n,\ldots,1\}$. To make this clearer and provide the aforementioned interpretation, we are going to define an uncountable family of discrete distributions supported on $\{0,1/n,\ldots,1\}$. Specifically, for any $u \in [0,1]$, let $w_u^{(n)}$ be the probability mass function (p.m.f.) of a distribution supported on $\{0,1/n,\ldots,1\}$ satisfying
\begin{equation}
  \label{eq:wun}
  w_u^{(n)} \left( \frac{i}{n} \right) := p_i^{(n)}(u), \qquad i \in \{0,\dots,n\}.
\end{equation}
Note in passing that the d.f.s in $\Gn$ can be recovered from the p.m.f.s $(w_u^{(n)})_{u \in [0,1]}$ using the expressions
\begin{equation}
  \label{eq:Grsurv}
  G_r^{(n)}(u) = \sum_{i = r}^n p_i^{(n)}(u) = \sum_{i = r}^n w_u^{(n)} \left( \frac{i}{n} \right), \qquad u \in [0,1], \, r \in [n].
\end{equation}
Also, for any $u \in [0,1]$, let $\Wc_u^{(n)}$ and $\bar \Wc_u^{(n)}$ be the d.f.\ and survival function, respectively, corresponding to $w_u^{(n)}$, that is, 
\begin{equation}
  \label{eq:Wcu}
\Wc_u^{(n)}(x) = \sum_{\substack{i=0 \\ i/n \leq x}}^n w_u^{(n)}\left( \frac{i}{n} \right) \qquad \bar \Wc_u^{(n)}(x) = \sum_{\substack{i=0 \\ i/n > x}}^n w_u^{(n)}\left( \frac{i}{n} \right), \qquad x \in \R.
\end{equation}

Next, we enlarge the initial probability space to define a $d$-dimensional random vector $\bm V = (V_1,\dots,V_d)$ with independent standard uniform components, independent of the data $\Xc_n$. This will allow us to define two stochastic processes (the second one will be defined in Section~\ref{sec:ddim:smooth}). For any univariate d.f.\ $K$, let $K^{-1}$ denote its associated quantile function (generalized inverse) defined by $K^{-1}(y) := \inf\{x \in \R : K(x) \geq y \}$, $y \in [0,1]$, with the convention that $\inf \emptyset = \infty$. Then, let $(W_u^{(n)})_{u \in [0,1]}$ be the stochastic process with index set $[0,1]$ defined by
\begin{equation}
  \label{eq:marg:smooth}
  W_u^{(n)} := \Wc_u^{(n),-1}(V_1), \qquad u \in [0,1],
\end{equation}
where $\Wc_u^{(n),-1}$ is the quantile function corresponding to the discrete univariate d.f.\ $\Wc_u^{(n)}$ defined in~\eqref{eq:Wcu}. We call this process the marginal smoothing stochastic process. By the quantile transformation \citep[see, e.g.,][Lemma~1.2.2]{HofKojMaeYan18}, for any $u \in [0,1]$, $W_u^{(n)}$ has d.f.\ $\Wc_u^{(n)}$.

As a consequence of the above construction, under Conditions~\ref{cond:marg} and~\ref{cond:unif}, for any $u \in [0,1]$, 
$$
\Pr \left(W_{u}^{(n)}=\frac i n \right) = w_u^{(n)} \left( \frac{i}{n} \right) = p_i^{(n)}(u), \qquad i \in \{0,\dots,n\},
$$
and, from~\eqref{eq:unif:2}, \eqref{eq:unif} in Condition~\ref{cond:unif} can be simply rewritten as
\begin{equation}
  \label{eq:cond:unif}
  \Ex(W_{u}^{(n)}) = u \text{ for any } u \in [0,1].
\end{equation}

Finally, we can provide the following smoothing interpretation of the univariate d.f.s in $\Gn$. Its proof is given in~\ref{proofs:smooth}. 

\begin{prop}[Smoothing interpretation of the $G_r^{(n)}$]
  \label{prop:GrW}
  Let $\Gn = \big(G_r^{(n)}\big)_{r \in [n]}$ be a family of univariate d.f.s satisfying Conditions~\ref{cond:marg} and~\ref{cond:unif}. Then, for any $r \in [n]$, 
  $$
  G_r^{(n)}(u) =  \int_0^1 \1\left( \frac{r}{n} \leq w \right) \dd \Wc_{u}^{(n)}(w) = \Ex\left[ \1\left( \frac{r}{n} \leq W_u^{(n)} \right) \right], \qquad u \in [0,1],
  $$
  where $\Wc_{u}^{(n)}$ is given~\eqref{eq:Wcu} and $W_u^{(n)}$ is defined in~\eqref{eq:marg:smooth}.
\end{prop}

Keeping in mind that Condition~\ref{cond:unif} can be rewritten in terms of the marginal smoothing stochastic process via~\eqref{eq:cond:unif}, we see that, for any $r \in [n]$ and $u \in [0,1]$, Proposition~\ref{prop:GrW} suggests to interpret $G_r^{(n)}(u)$ as the weighted average
$$
\sum_{w \in \{0,1/n,\dots,1\}} \Pr(W_u^{(n)} = w) \1\left( \frac{r}{n} \leq w \right).
$$

\begin{remark}
 \label{rem:subclass}
 Notice that, from~\eqref{eq:Grsurv} and~\eqref{eq:Wcu}, for any $u \in [0,1]$, $i \in [n]$ and $j \in [d]$, $\bar\Wc_u^{(n)}((R_{n,ij}-1)/n) = G_{R_{n,ij}}^{(n)}(u)$. From Eq.~(10) in \cite{KojYi24}, we thus have that estimators of the form $\CnDnGn$ in~\eqref{eq:CnDnGn} are a subclass of the data-adaptive smooth empirical copulas introduced in the latter reference. 
\end{remark}

\subsection{Construction of families of univariate d.f.s.}

From Corollary~\ref{cor:copula}, to define an estimator $\CnDnGn$ in~\eqref{eq:CnDnGn} that is a genuine copula, one may choose a family $\Gn$ of univariate d.f.s satisfying Conditions~\ref{cond:marg} and~\ref{cond:unif}. While choosing $G_1^{(n)}, \dots, G_n^{(n)}$ such that Condition~\ref{cond:marg} is satisfied may not be too difficult, ensuring that Condition~\ref{cond:unif} additionally holds may be more complicated. Since from~\eqref{eq:Grsurv} the d.f.s can be regarded as functionals of the family $(w_u^{(n)})_{u \in [0,1]}$ in~\eqref{eq:wun}, it is natural to attempt to construct them from some suitable distributions supported on $\{0,1/n,\ldots,1\}$. This is formalized in the next proposition proven in~\ref{proofs:smooth}.

\begin{prop}[Construction of univariate d.f.s via discrete distributions]
  \label{prop:constr:Gr}
  Let $(\tilde w_u^{(n)})_{u \in [0,1]}$ be an uncountable family of p.m.f.s of distributions supported on $\{0,1/n,\ldots,1\}$ such that, for any $0 \leq u \leq v \leq 1$ and $r \in [n]$,
  \begin{equation}
    \label{eq:sto}
    \sum_{i = r}^n \tilde w_u^{(n)} \left( \frac{i}{n} \right) \leq \sum_{i = r}^n \tilde w_v^{(n)} \left( \frac{i}{n} \right)
  \end{equation}
  and, for any $u \in [0,1]$,
  \begin{equation}
    \label{eq:w:expect}
    \sum_{i=0}^n \frac i n  \tilde w_u^{(n)} \left( \frac{i}{n} \right) = u.
  \end{equation}
  Then the functions $G_1, \dots,G_n$ defined, for any $x \in \R$, by
  \begin{equation}
    \label{eq:Gr:tildew}  
    G_r^{(n)}(x) :=
    \begin{cases}
      0, & \text{if } x < 0, \\
      \displaystyle \sum_{i = r}^n \tilde w_x^{(n)} \left( \frac{i}{n} \right), & \text{if } x \in [0,1], \\
      1, & \text{if } x > 1,                                                              
    \end{cases}
  \end{equation}
  are continuous univariate d.f.s and $\Gn := \big(G_r^{(n)}\big)_{r \in [n]}$ satisfies Conditions~\ref{cond:marg} and~\ref{cond:unif}. 
\end{prop}

\begin{remark}
  \label{rem:wun}
  It is easy to verify that when a family of univariate d.f.s $\Gn$ is constructed via an uncountable family of p.m.f.s $(\tilde w_u^{(n)})_{u \in [0,1]}$ as in Proposition~\ref{prop:constr:Gr}, the family of p.m.f.s $(w_u^{(n)})_{u \in [0,1]}$ defined from $\Gn$ via~\eqref{eq:pin} and~\eqref{eq:wun} coincides with $(\tilde w_u^{(n)})_{u \in [0,1]}$.
\end{remark}

Hereafter, we discuss two possible choices for the generating family $(\tilde w_u^{(n)})_{u \in [0,1]}$ in Proposition~\ref{prop:constr:Gr}. These two choices were considered in \cite{KojYi24,KojYi24b} and were inspired by the study of the empirical beta copula carried out in \cite{SegSibTsu17}.

\subsubsection{Binomial construction}
\label{sec:bin}

A first possible choice consists of taking for $(\tilde w_u^{(n)})_{u \in [0,1]}$ the family $(b_u^{(n)})_{u \in [0,1]}$ defined, for any $u \in [0,1]$, by
  \begin{equation}
    \label{eq:bun}
    b_u^{(n)}(i/n) := \binom ni u^i(1-u)^{n-i}, \qquad i \in \{0,\dots,n\},
  \end{equation}
  that is, for any $u \in [0,1]$, $b_u^{(n)}$ is defined from the p.m.f.\ of the binomial with parameters $n$ and $u$. The fact that~\eqref{eq:sto} holds for this choice is verified in Lemma~28 of \cite{KojYi24}. The verification of~\eqref{eq:w:expect} immediately follows from the expression of the expectation of a binomial distribution. For any $r \in [n]$, the univariate d.f.\ $G_r^{(n)}$ in~\eqref{eq:Gr:tildew} is then
\begin{equation}
  \label{eq:Fr:binom}
  F_r^{(n)}(u) = \sum_{i=r}^n b_u^{(n)} \left( \frac{i}{n} \right) = \sum_{i=r}^n \binom ni u^i(1-u)^{n-i} \qquad u \in [0,1],
\end{equation}
which is well-known to be an equivalent expression of the d.f.\ of the beta distribution with shape parameters $\alpha = r$ and $\beta = n + 1 - r$ (and which appears in the expression of the empirical beta copula $\Cnbeta$ in~\eqref{eq:ebc}). As we continue, we shall denote the constructed family of univariate d.f.s as $\Bn := \big( F_r^{(n)} \big)_{r \in [n]}$.

\begin{remark}\label{rem:yangetal}
When $\Gn=\Bn$, the estimator $\CnDnGn$ in~\eqref{eq:CnDnGn} is closely related to the empirical composite Bernstein copula of \citet[Section~3.1]{YanCheWanWan15}. The underlying composite Bernstein construction is, in turn, recovered as a special case of the multivariate composite copula framework of \citet[Sections~2.2 and~3.1]{XieFanYanBu22}. While \citet{YanCheWanWan15} introduce the empirical composite Bernstein copula as an empirical plug-in version of their construction and study some of its asymptotic properties, \citet{XieFanYanBu22} develop a more general copula construction but do not introduce a corresponding nonparametric estimator.
\end{remark}

\subsubsection{Beta-binomial construction}
\label{sec:bb}
  
A second choice consists of using the beta-binomial distribution in the construction instead. Recall first that the p.m.f.\ of the beta-binomial distribution with parameters $n \in \N$, $\alpha > 0$ and $\beta > 0$, is given, for any $i \in \{0,\dots,n\}$, by
$$
bb \big(i; n, \alpha, \beta \big) = \binom{n}{i} \frac{B \big(i + \alpha, n - i + \beta \big)}{B \big(\alpha, \beta \big)}, \qquad i \in \{0,\dots,n\},
$$
where $B$ is the beta function. Since $B$ is continuous as a function on $(0,\infty)^2$, so is the function $(\alpha, \beta) \mapsto bb \big(i; n, \alpha, \beta \big)$ for fixed $n \in \N$ and $i \in \{0,\dots,n\}$. Expressing $B$ in terms of the Gamma function $\Gamma$ and using its properties, the following lemma can be verified. 

\begin{lem}
  \label{lem:bb}
  For any $\beta_0 > 0$,
  $$
  \lim_{(\alpha,\beta) \to (0, \beta_0)} bb \big(0; n, \alpha, \beta \big) = 1 \qquad \text{ and } \qquad \forall i \in [n], \, \lim_{(\alpha,\beta) \to (0, \beta_0)} bb \big(i; n, \alpha, \beta \big) = 0.
  $$
  For any $\alpha_0 > 0$,
  $$
  \forall i \in \{0,\dots,n-1\}, \, \lim_{(\alpha,\beta) \to (\alpha_0, 0)} bb \big(i; n, \alpha, \beta \big) = 0  \qquad \text{ and } \qquad  \lim_{(\alpha,\beta) \to (\alpha_0, 0)} bb \big(n; n, \alpha, \beta \big) = 1.
  $$
\end{lem}

As we continue, we consider that the p.m.f.\ of the beta-binomial as a function of $\alpha$ and $\beta$ is extended by continuity as per Lemma~\ref{lem:bb}. We can now detail the beta-binomial construction. Let $\rho \in (1, n)$. It consists of taking for $(\tilde w_u^{(n)})_{u \in [0,1]}$ the family $(b_{\rho,u}^{(n)})_{u \in [0,1]}$ defined, for any $u \in [0,1]$, by
  \begin{equation}
    \label{eq:brhoun}
    b_{\rho,u}^{(n)}(i/n) :=  bb \big(i; n, c_\rho u, c_\rho (1 -u) \big), \qquad i \in \{0,\dots,n\},
  \end{equation}
  where $c_\rho := (n - \rho)/(\rho - 1)$. The additional parameter $\rho \in (1,n)$ controls, for any $u \in [0,1]$, how much more dispersed $b_{\rho,u}^{(n)}$ is compared to $b_u^{(n)}$ in~\eqref{eq:bun} \citep[see][Section~4.1 for more details]{KojYi24}. The fact that~\eqref{eq:sto} holds for this choice is verified in Lemma~30 of the previous reference. The verification of~\eqref{eq:w:expect} immediately follows from the expression of the expectation of a beta-binomial distribution. For any $r \in [n]$, we shall then denote the univariate d.f.\ constructed via~\eqref{eq:Gr:tildew} by $F_{\rho,r}^{(n)}$. The latter is thus given by
\begin{equation}
  \label{eq:Fr:bb}
 F_{\rho,r}^{(n)}(u) = \sum_{i = r}^n b_{\rho,u}^{(n)} \left( \frac{i}{n} \right),  \qquad u \in [0,1].
\end{equation}
As we continue, we shall denote the constructed family of univariate d.f.s as $\Bn_\rho := \big( F_{\rho,r}^{(n)} \big)_{r \in [n]}$. Lemma C.2 in the supplement to \cite{KojYi24b} shows that, for any $r \in [n]$, $F_{\rho,r}^{(n)}$ is strictly increasing on $[0,1]$. 

Interestingly enough, for fixed $n \in \N$, $u \in [0,1]$ and $i \in \{0,\dots,n\}$, it can be verified from~\eqref{eq:brhoun} that the function $\rho \mapsto b_{\rho,u}^{(n)}(i/n)$ is continuous on $(1, n)$ and, for instance, using results in Chapter~6 of \cite{JohKemKot05}, that $\lim_{\rho \downarrow 1} b_{\rho,u}^{(n)}(i/n) = b_u^{(n)}(i/n)$. This suggests to extend ``by continuity'' the construction of the family $\Bn_\rho$ to allow $\rho = 1$ by setting $\Bn_1 := \Bn$, where $\Bn$ is the family resulting from the binomial construction in Section~\ref{sec:bin}.

\begin{figure}[!htbp]
  \begin{center}
    \includegraphics*[width=1\linewidth]{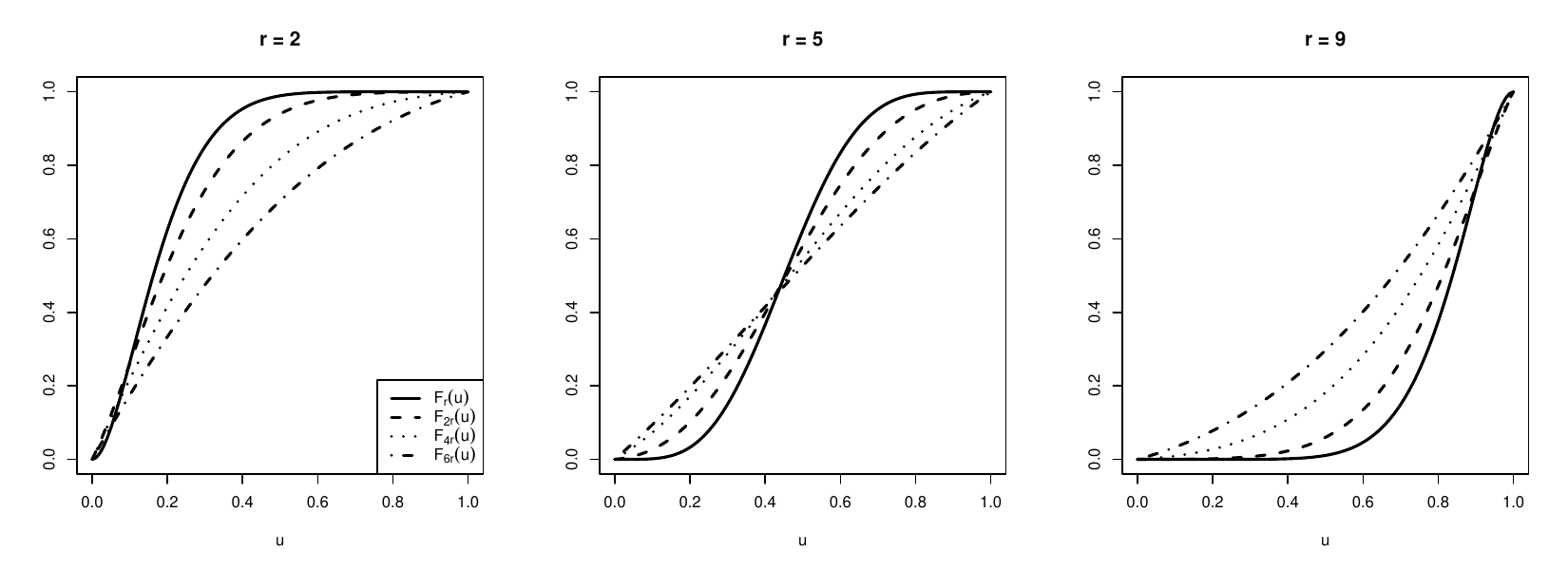}
    \caption{\label{fig:Gnr} Graphs of the functions $F_r^{(n)}$ in~\eqref{eq:Fr:binom} and $F_{\rho,r}^{(n)}$ in~\eqref{eq:Fr:bb} for $n = 10$, $r \in \{2, 5, 9\}$ and $\rho \in \{2,4,6\}$. The solid curves correspond to $F_r^{(n)}$. The other curves correspond to  $F_{\rho,r}^{(n)}$ for $\rho \in \{2,4,6\}$.} 
\end{center}
\end{figure}

Graphs of the functions $F_r^{(n)}$ in~\eqref{eq:Fr:binom} and $F_{\rho,r}^{(n)}$ in~\eqref{eq:Fr:bb} are shown in Figure~\ref{fig:Gnr} for $n = 10$, $r \in \{2, 5, 9\}$ and $\rho \in \{2,4,6\}$. They empirically confirm that the amount of smoothing increases with $\rho$ and that the binomial construction can be regarded as the limit of the beta-binomial construction when $\rho$ tends to $1$. 

\subsection{Smoothing interpretation of $\CnDnGn$}
\label{sec:ddim:smooth}

Let $\Gn$ be a family of univariate d.f.s satisfying Conditions~\ref{cond:marg} and~\ref{cond:unif}. We shall now show that $\CnDnGn$ in~\eqref{eq:CnDnGn} can be interpreted as a smoothing of the empirical copula in~\eqref{eq:ec}.  

Recall that $D_n$ in the expression of $\CnDnGn$ in~\eqref{eq:CnDnGn} is a copula (possibly depending on the data $\Xc_n$). Then, from Sklar's Theorem for survival functions \citep[see, e.g.,][Theorem~2.5.1]{HofKojMaeYan18}, for any $\bm u = (u_1, \dots, u_d) \in [0,1]^d$, the function from $\R^d$ to $[0,1]$ defined by
\begin{equation}
  \label{eq:barWcu}
  \bar \Wc_{n,\bm u}(\bm x) := D_n\big (\bar \Wc_{u_1}^{(n)}(x_1), \dots, \bar \Wc_{u_d}^{(n)}(x_d) \big), \qquad \bm x \in \R^d,
\end{equation}
is a $d$-dimensional survival function (possibly depending on $\Xc_n$ through $D_n$) whose univariate margins are the univariate survival functions $\bar \Wc_{u_1}^{(n)}, \dots, \bar \Wc_{u_d}^{(n)}$ generically given by~\eqref{eq:Wcu}. Also, for any $\bm u \in [0,1]^d$, let $\Wc_{n,\bm u}$ be the $d$-dimensional d.f.\ corresponding to $\bar \Wc_{n,\bm u}$ in~\eqref{eq:barWcu} (whence $\Wc_{n,\bm u}$ may also depend on $\Xc_n$). Then, following for instance \citet[Section~1.3]{Rus13}, for any $\bm u \in [0,1]^d$, let $\tau^{-1}_{\Wc_{n,\bm u}}$ denote the so-called multivariate quantile transformation characterized by the property that the random vector $\tau ^{-1}_{\Wc_{n,\bm u}}(\bm V)$ has d.f.\ $\Wc_{n,\bm u}$, where $\bm V$ is the $d$-dimensional random vector with standard uniform components defined in Section~\ref{sec:univ:smooth}. Note in passing that the multivariate quantile transformation is known as the conditional distribution method when the target d.f.\ is a copula \citep[see, e.g.,][Section~2.7]{HofKojMaeYan18} and can be regarded as a generalization of the inverse of the well-known transformation of \cite{Ros52}.

To obtain the desired smoothing interpretation of $\CnDnGn$, we next define a $d$-dimensional stochastic process $\big(\bm W_{n, \bm u} \big)_{\bm u \in [0,1]^d}$ with index set $[0,1]^d$ such that
\begin{equation}
  \label{eq:smooth:stoch}
  \bm W_{n, \bm u} := \tau^{-1}_{\Wc_{n,\bm u}}(\bm V), \qquad \bm u \in [0,1]^d.
\end{equation}
We call this stochastic process the $d$-dimensional smoothing stochastic process. Unlike the marginal smoothing stochastic process $(W_u^{(n)})_{u \in [0,1]}$ defined in Section~\ref{sec:univ:smooth} which depends only on the family $\Gn$ of univariate d.f.s (or equivalently on the p.m.f.s $(w_u^{(n)})_{u \in [0,1]}$ defined in~\eqref{eq:wun}), the $d$-dimensional smoothing stochastic process $\big(\bm W_{n, \bm u} \big)_{\bm u \in [0,1]^d}$ depends additionally on the copula $D_n$ (and thus possibly on $\Xc_n$).


The interpretation of $\CnDnGn$ in~\eqref{eq:CnDnGn} as a smoothing of the empirical copula in~\eqref{eq:ec} is formalized in the following result proven in~\ref{proofs:smooth}.

\begin{prop}[$\CnDnGn$ is a smoothing of the empirical copula]
  \label{prop:smooth}
  Let $\Gn = \big(G_r^{(n)}\big)_{r \in [n]}$ be a family of univariate d.f.s satisfying Conditions~\ref{cond:marg} and~\ref{cond:unif}. Then, for any $\bm u \in [0,1]^d$,
  $$
  \CnDnGn(\bm u) = \Ex\left[C_n(\bm W_{n, \bm u}) \mid \sigma(\Xc_n) \right],
  $$
  where $\sigma(\Xc_n) = \sigma(\bm X_1,\dots,\bm X_n)$ denotes the $\sigma$-field generated by the data $\Xc_n$.
\end{prop}

For any $\bm u \in [0,1]^d$, the previous result thus suggests to interpret $\CnDnGn(\bm u)$ as the weighted average
$$
\sum_{\bm w \in \{0,1/n,\dots,1\}^d} \Pr \big(\bm W_{n, \bm u} = \bm w \mid \sigma(\Xc_n)\big) \Cn(\bm w).
$$

\subsection{Sampling from the estimator}

To sample from $\CnDnGn$ in~\eqref{eq:CnDnGn}, it simply suffices to exploit the fact that it is a mixture of $d$-dimensional d.f.s. Indeed, from Proposition~\ref{prop:mixture}, $\CnDnGn$ is a mixture of the $H_{n,i}$ in~\eqref{eq:Hni}. The sampling algorithm is then conceptually the same as Algorithm~3.2 of \citet{KirSegTsu21} or Algorithm~3.2 of \citet{KojYi24b}. 

\begin{algo}(Sampling from $\CnDnGn$)
  \label{algo:sampling}
  \begin{enumerate}
  \item Generate $I$ from the discrete uniform distribution on $\{1,\dots,n\}$.
  \item Generate a random variate $\bm V$ from 
    $H_{n,I}$. To do so:
    \begin{enumerate}
    \item Generate a random variate $\bm U$ from the copula $D_n$ independently of $I$.
    \item A random variate from 
      $H_{n,I}$ is then
      $$
      \bm V = \Big(G_{R_{n, I1}}^{(n),-1}(U_1),\dots, G_{R_{n, Id}}^{(n),-1}(U_d)\Big).
      $$
    \end{enumerate}
  \end{enumerate}
\end{algo}

Clearly, to implement Algorithm~\ref{algo:sampling} one needs to be able to generate a random variate from the copula $D_n$ and compute the generalized inverses $G_r^{(n),-1}$, $r \in [n]$. The latter is for instance straightforward when $\Gn = \Bn$, where $\Bn$ is the family of univariate d.f.s resulting from the binomial construction in Section~\ref{sec:bin}. Indeed, in that case, the $G_r^{(n)}$ are the specific beta d.f.s in~\eqref{eq:Fr:binom}. When $\Gn$ is taken to be the family $\Bn_\rho$ constructed in Section~\ref{sec:bb} for some $\rho \in (1,n)$, the $G_r^{(n)}$ are the $F_{\rho, r}^{(n)}$ in~\eqref{eq:Fr:bb}. From Lemma C.2 in the supplement to \cite{KojYi24b}, the latter are continuous strictly increasing d.f.s and one can proceed by numerical root finding to obtain accurate approximations of the $G_r^{(n),-1}$, $r \in [n]$.

\subsection{Asymptotics of the estimator}

We finally provide the first-order asymptotics of $\CnDnGn$ in~\eqref{eq:CnDnGn} as an estimator of the underlying copula $C$. We do so under the assumption that $\Gn = \big(G_r^{(n)}\big)_{r \in [n]}$ is a family of univariate d.f.s satisfying Conditions~\ref{cond:marg} and~\ref{cond:unif}.
Following Section~\ref{sec:ddim:smooth} and Proposition~\ref{prop:smooth} in particular, we have that, for any $\bm u \in [0,1]^d$,
$$
\CnDnGn(\bm u) = \int_{[0,1]^d} \Cn(\bm w) \dd \Wc_{n,\bm u}(\bm w),
$$
where $\Wc_{n,\bm u}$ is the $d$-dimensional d.f.\ corresponding to the $d$-dimensional survival function $\bar \Wc_{n,\bm u}$ in~\eqref{eq:barWcu}. This implies that, under Conditions~\ref{cond:marg} and~\ref{cond:unif}, $\CnDnGn$ belongs to the possibly data-adaptive class of estimators studied in \citet{KojYi24, KojYi24b} (see also Remark~\ref{rem:subclass}).

Define the classical empirical copula process and its $\CnDnGn$-based counterpart by
\begin{equation}
  \label{eq:Cbn}
  \Cbn(\bm u) := \sqrt n \big( \Cn(\bm u)-C(\bm u) \big), \qquad \bm u\in[0,1]^d,
\end{equation}
and
\begin{equation}
  \label{eq:CbnDnGn}
  \CbnDnGn(\bm u) := \sqrt n \left( \CnDnGn(\bm u)  - C(\bm u) \right),  \qquad \bm u\in[0,1]^d,
\end{equation}
respectively.

As we continue, all convergences are with respect to $n \to \infty$. Furthermore, the arrow~`$\leadsto$' denotes weak convergence in the sense of Definition~1.3.3 in \cite{vanWel96} and $\ell^\infty([0,1]^d)$ represents the space of all bounded real-valued functions on $[0,1]^d$ equipped with the uniform metric. The following result is a specialization of the results given in \citet[Section~6]{KojYi24}.

\begin{prop}[First-order asymptotics of $\CnDnGn$]
  \label{prop:asym}
  Let $\Gn = \big(G_r^{(n)}\big)_{r \in [n]}$ be a family of univariate d.f.s satisfying Conditions~\ref{cond:marg} and~\ref{cond:unif}. Assume furthermore that, for any $j \in [d]$, the partial derivative $\dot C_j(\bm u):=\partial C(\bm u)/\partial u_j$ exists and is continuous on $\{\bm u\in[0,1]^d:u_j\in(0,1)\}$ (extend $\dot C_j$ to $[0,1]^d$ by setting $\dot C_j(\bm u):=0$ whenever $u_j\in\{0,1\}$). Suppose in addition that there exists a constant $\kappa > 0$ such that, for any $n \geq 1$ and $u \in [0,1]$,
  \begin{equation}
    \label{eq:var:cond}
    \int_{[0,1]} w^2 \dd \Wc_{u}^{(n)}(w) - u^2 \le \kappa\frac{u(1-u)}{n},
  \end{equation}
  where $\Wc_{u}^{(n)}$ is the univariate d.f.\ defined in~\eqref{eq:Wcu}. Then
  $$
  \sup_{\bm u\in[0,1]^d} \left| \CbnDnGn(\bm u) - \Cbn(\bm u) \right| = o_{\Pr}(1).
  $$
  Consequently, $\CbnDnGn \leadsto \Cb_C$ in $\ell^\infty([0,1]^d)$, where
  $$
  \Cb_C(\bm u) = \Bb_C(\bm u) - \sum_{j=1}^d \dot C_j(\bm u) \Bb_C(\bm u_{[j]}), \qquad \bm u\in[0,1]^d,
  $$
  with $\Bb_C$ a $C$-Brownian bridge, that is, a tight centered Gaussian process with covariance
  $$
  \Cov \big(\Bb_C(\bm u), \Bb_C(\bm v) \big) = C(\bm u\wedge\bm v)-C(\bm u)C(\bm v), \qquad \bm u, \bm v \in [0,1]^d,
  $$
  and, for any $\bm u \in [0,1]^d$, $\bm u_{[j]}$ the vector of $[0,1]^d$ obtained from $\bm u$ by replacing each of its coordinates except the $j$th by 1.
\end{prop}

As one can see, the $\CnDnGn$-based empirical copula process in~\eqref{eq:CbnDnGn} is asymptotically equivalent to the classical empirical copula process $\Cbn$ in~\eqref{eq:Cbn} as long as the family of univariate d.f.s $\Gn$ satisfies~\eqref{eq:var:cond}. Interestingly enough, the copula $D_n$ plays no role in the first-order asymptotics of $\CnDnGn$.

\begin{remark}[Verification of~\eqref{eq:var:cond} for the families $\Bn$ and $\Bn_\rho$]
\label{rem:var:cond:bb}
For $u \in [0,1]$, recall the definition of $W_u^{(n)}$ in~\eqref{eq:marg:smooth} and that Condition~\ref{cond:unif} can then be rewritten as~\eqref{eq:cond:unif}. We thus immediately see that the left-hand side of~\eqref{eq:var:cond} is $\Var(W_u^{(n)})$. From Section~\ref{sec:bin}, when $\Gn = \Bn$, for any $u \in [0,1]$, we have that $w_u^{(n)}$ in~\eqref{eq:wun} is $b_u^{(n)}$ in~\eqref{eq:bun} (see Remark~\ref{rem:wun}), so that $nW_u^{(n)}$ follows a binomial distribution with parameters $n$ and~$u$. Hence, for any $u \in [0,1]$, $\Var(W_u^{(n)}) = u(1-u)/n$ and~\eqref{eq:var:cond} holds with $\kappa=1$. Similarly, when $\Gn = \Bn_\rho$ for some $\rho \in (1, n)$, for any $u \in [0,1]$, $w_u^{(n)}$ in~\eqref{eq:wun} is $b_{\rho, u}^{(n)}$ in~\eqref{eq:brhoun}, so that $nW_u^{(n)}$ follows the beta-binomial distribution with parameters $n$, $\alpha = c_\rho u$ and $\beta = c_\rho(1-u)$ extended as in Section~\ref{sec:bb}. Thus, for any $u \in [0,1]$, $\Var(W_u^{(n)})=\rho u(1-u)/n$ and \eqref{eq:var:cond} holds with $\kappa = \rho$. 
\end{remark}

\section{Tail copulas of the smooth estimators}
\label{sec:tc}

We now turn to the finite-sample tail behavior of $\CnDnGn$ in~\eqref{eq:CnDnGn}. We first derive its lower tail copula under a lower tail scaling condition on the family of d.f.s $\Gn$. We then show that the upper tail theory follows from the lower tail result applied to the survival copula of the estimator.

Let us first recall the definitions of lower and upper tail copulas \citep[see, e.g.,][]{SchSta06,JoeLiNik10,KoiKatHof23,KirLeeSeg25}. To do so, we first need some additional notation. As we continue, let $\Eb_d := [0,\infty]^d\setminus\{(\infty,\dots,\infty)\}$. Then, for any $d$-dimensional copula $E$, $\bm x = (x_1,\dots,x_d) \in \Eb_d$ and $t \geq 0$, we adopt the conventions that
\begin{equation}
  \label{eq:conventions}
  t\infty := \infty, \qquad  t\bm x := (tx_1, \dots,tx_d) \qquad \text{and} \qquad E(\bm x) := E\bigl( \bm x \wedge \bm 1 \bigr),
\end{equation}
where $\wedge$ denotes the componentwise minimum and $\bm 1 = (1, \dots, 1) \in \R^d$.

\begin{defn}[Lower tail copula]
\label{defn:ltc}
Let $E$ be a $d$-dimensional copula. The lower tail copula of $E$ is the function from $\Eb_d$ to $[0,\infty)$ defined by
$$
\Ltc_E(\bm x) := \lim_{t \downarrow 0} \frac{E(t\bm x)}{t}, \qquad \bm x \in \Eb_d,
$$
provided the limit exists for every $\bm x\in \Eb_d$. 
\end{defn}

\begin{defn}[Upper tail copula]
\label{defn:utc}
Let $E$ be a $d$-dimensional copula and let $\bar E$ denote its survival copula. If $\bar E$ admits a lower tail copula, the upper tail copula of $E$ is defined by
$$
\Utc_E(\bm x) := \Ltc_{\bar E}(\bm x),\qquad \bm x\in \Eb_d.
$$
\end{defn}

Let $E$ be a $d$-dimensional copula. When it exists, the upper tail copula of $E$ is thus merely the lower tail copula of $\bar E$. From the above definitions, notice also that $\Ltc_E(\bm x) = \Utc_E(\bm x) = 0$ as soon as one component of $\bm x \in \Eb_d$ is zero and that lower and upper tail copulas are 1-homogeneous, that is, for any $\bm x \in \Eb_d$ and $s \in (0, \infty)$,
\begin{equation}\label{eq:ltc:1hom}
\Ltc_E(s \bm x) = s \Ltc_E(\bm x) \quad\text{ and }\quad \Utc_E(s \bm x) = s \Utc_E(\bm x).
\end{equation}

Next, for any nonempty subset $K = \{k_1,\dots,k_{|K|}\}$ of $[d]$ with $k_1 < \dots < k_{|K|}$ and $\bm u \in [0,1]^{|K|}$, let $\bm u^{(K)}$ denote the vector of $[0,1]^d$ defined by $u^{(K)}_{k_j} := u_j$ if $j \in [|K|]$ and $u_\ell^{(K)}:=1$ for $\ell\notin K$. Then, for any $K \subseteq [d]$, $K \neq \emptyset$, we let $E^{(K)}$ denote the $K$-margin of $E$ defined by $E^{(K)}(\bm u) := E(\bm u^{(K)})$, $\bm u \in [0,1]^{|K|}$. From Definitions~\ref{defn:ltc} and~\ref{defn:utc}, note that if $E$ admits a lower (resp.\ upper) tail copula, so does $E^{(K)}$ for all $K \subseteq [d]$, $K \neq \emptyset$. The previous notation then allows us to define the margins of lower and upper tail copulas as follows. For any $K \subseteq [d]$, $K \neq \emptyset$, the $K$-margin of $\Ltc_E$ (resp.\ $\Utc_E$) is defined by
\begin{equation}
  \label{eq:Kmarg}
  \Ltc_E^{(K)} := \Ltc_{E^{(K)}} \qquad \text{(resp. } \Utc_E^{(K)} := \Utc_{E^{(K)}}).
\end{equation}

The following lemma is proven in~\ref{proofs:tc}.

\begin{lem}[Coordinates at infinity]
  \label{lem:coord:inf}
  For any $\bm x \in \Eb_d$, let
\begin{equation}
  \label{eq:Ix}
  I(\bm x) := \{j\in[d]:x_j<\infty\}.
\end{equation}
Then, for any $d$-dimensional copula $E$ admitting a lower tail copula,
\begin{equation*}
\label{eq:Ltc:Ix}
\Ltc_E(\bm x) = \Ltc_E^{(I(\bm x))}\left((x_j)_{j\in I(\bm x)}\right), \qquad \bm x \in \Eb_d.
\end{equation*}
Similarly, for any $d$-dimensional copula $E$ admitting an upper tail copula,
\begin{equation}
\label{eq:Utc:Ix}
\Utc_E(\bm x) = \Utc_E^{(I(\bm x))}\left((x_j)_{j\in I(\bm x)}\right), \qquad \bm x \in \Eb_d.
\end{equation}
\end{lem}

\begin{example}
For instance, for any $d$-dimensional copula $E$ admitting a lower tail copula and $\bm x \in \Eb_d$ such that $I(\bm x) = \{1, 2\}$, $\Ltc_E(x_1,x_2,\infty,\dots,\infty) = \Ltc_E^{(\{1,2\})}(x_1,x_2)$. In particular, for those $\bm x \in \Eb_d$ such that $I(\bm x) = \{j\}$ for some $j \in [d]$,
$$
\Ltc_E(\infty,\dots,\infty,x_j,\infty,\dots,\infty) = \Ltc_E^{(\{j\})}(x_j) = \Ltc_{E^{(\{j\})}}(x_j) = \lim_{t\downarrow0}\frac{E^{(\{j\})}(tx_j)}{t}=\lim_{t\downarrow0}\frac{tx_j}{t} = x_j,
$$
since for all sufficiently small $t >0$ we have $t x_j \wedge 1 = t x_j$ and the restriction of the univariate margin $E^{(\{j\})}$ of $E$ to $[0,1]$ is the identity function. 
\end{example}

Tail dependence coefficients arise as particular evaluations of tail copulas when the latter exist \citep[see, e.g.,][]{SchSta06}.

\begin{defn}[Lower and upper tail dependence coefficients]
\label{defn:tdc}
Let $E$ be a $d$-dimensional copula. For any $K \subseteq [d]$ with $|K|\ge2$, the $K$-lower tail dependence coefficient $\Lambda^{(K)}_E$ is defined by
$$
\Lambda^{(K)}_E := \lim_{t\downarrow0}
\frac{
E^{(K)}(t,\dots,t)
}{t},
$$
whenever the limit exists. Thus, if $E$ admits a lower tail copula, $\Lambda^{(K)}_E = \Ltc_{E}^{(K)}(1,\dots,1)$. Similarly, for any $K\subseteq[d]$ with $|K| \ge 2$, the $K$-upper tail dependence coefficient $\Upsilon^{(K)}_E$ is defined by
$$
\Upsilon^{(K)}_E := \lim_{t\downarrow0}
\frac{
\bar E^{(K)}(t,\dots,t)
}{t},
$$
whenever the limit exists. Hence, if $E$ admits an upper tail copula, $\Upsilon^{(K)}_E = \Utc_{E}^{(K)}(1,\dots,1)$. When $d = 2$, we shall simply write $\Lambda_E$ for $\Lambda^{(\{1,2\})}_E$ and $\Upsilon_E$ for $\Upsilon^{(\{1,2\})}_E$.
\end{defn}


\subsection{Lower tail copula of $\CnDnGn$}

We investigate the existence of the lower tail copula of $\CnDnGn$ in~\eqref{eq:CnDnGn} under the assumption that the univariate d.f.s in $\Gn = \big(G_r^{(n)}\big)_{r \in [n]}$ satisfy the following condition describing their first-order behavior as $u \downarrow 0$.


\begin{cond}[Lower first-order tail scaling for the d.f.s in $\Gn$]
\label{cond:lts}
For every $r \in [n]$, there exists a constant $\lambda_r^{(n)}$ 
such that
\begin{equation*}
\label{eq:q-first-order-scaling}
\lim_{u \downarrow 0} \frac{G_r^{(n)}(u)}{u}  = \lambda_r^{(n)}.
\end{equation*}
\end{cond}

Note in passing that, under Conditions~\ref{cond:marg} and~\ref{cond:unif}, the limit in Condition~\ref{cond:lts}, can be rewritten in a more informative way as $\lim_{u \downarrow 0} \big(G_r^{(n)}(u) - G_r^{(n)}(0)\big) / (u - 0)$. Then, Condition~\ref{cond:lts} is equivalent to the existence of a finite right derivative of $G_r^{(n)}$ at zero.




We are now ready to provide the main result of this section. Its proof is given in~\ref{proofs:tc}.

\begin{thm}[Lower tail copula of the estimator]
\label{thm:ltc:CnDnGn}
Let $\Gn$ satisfy Conditions~\ref{cond:marg}, \ref{cond:unif} and~\ref{cond:lts}, and assume that the lower tail copula $\Ltc_{D_n}$ of $D_n$ exists. Then the lower tail copula of $\CnDnGn$ exists and is given by
\begin{equation}
\label{eq:ltc:CnDnGn}
\Ltc_{\CnDnGn}(\bm x) = \frac{1}{n} \sum_{i=1}^n \Ltc_{D_n}\left(\lambda_{R_{n,i1}}^{(n)} x_1, \dots, \lambda_{R_{n,id}}^{(n)} x_d \right), 
\qquad \bm x\in \Eb_d,
\end{equation}
with the convention already adopted in~\eqref{eq:conventions} that $t \infty := \infty$ for all $t \geq 0$.

\end{thm}

\begin{remark}
Equation~\eqref{eq:ltc:CnDnGn} separates the roles of the two ingredients $D_n$ and $\Gn$ arising in the construction of $\CnDnGn$ in~\eqref{eq:CnDnGn}. The lower tail copula $\Ltc_{D_n}$ determines the shape of the induced tail dependence whereas the coefficients $\lambda_r^{(n)}$, $r \in [n]$, determine how the observed ranks rescale its arguments. More precisely, the contribution of observation $\bm X_i$ is obtained by evaluating $\Ltc_{D_n}$ at coordinates $\lambda_{R_{n,ij}}^{(n)} x_j$, $j\in[d]$, so that different observed rank vectors generally produce different rescalings. Finally, the estimator's lower tail copula is the empirical average of these rank-specific contributions.
\end{remark}

\begin{remark}
The computations in the proof of Theorem~\ref{thm:ltc:CnDnGn} are closely related to those carried out in the so-called distorted-mixture copula construction context considered in \cite{LiYueYan14}; see Eq.~(8) in the proof of their Proposition~2.
\end{remark}

The following result is an immediate consequence of Definition~\ref{defn:tdc}, Lemma~\ref{lem:coord:inf} and Theorem~\ref{thm:ltc:CnDnGn}.

\begin{cor}[Lower tail dependence coefficients of $\CnDnGn$]
Under the assumptions of Theorem~\ref{thm:ltc:CnDnGn}, for any $K \subseteq [d]$ with $|K| \ge 2$,
\begin{equation*}
\label{eq:ltdc:CnDnGn}
\Lambda_{\CnDnGn}^{(K)} = \frac1n\sum_{i=1}^n \Ltc_{D_n}^{(K)}\left( \left(\lambda_{R_{n,ij}}^{(n)} \right)_{j \in K} \right).
\end{equation*}
In particular, when $d=2$, the lower tail dependence coefficient of $\CnDnGn$ is
\begin{equation*}
\label{eq:ltdc:CnDnGn:2}
\Lambda_{\CnDnGn}=\frac1n\sum_{i=1}^n \Ltc_{D_n} \left(\lambda_{R_{n,i1}}^{(n)},\lambda_{R_{n,i2}}^{(n)}\right).
\end{equation*}
\end{cor}

\subsection{Survival copula of  $\CnDnGn$}

From Definition~\ref{defn:utc}, we see that to derive the upper tail version of Theorem~\ref{thm:ltc:CnDnGn}, we first need to compute the survival copula of $\CnDnGn$. The following result is proven in~\ref{proofs:tc}.

\begin{prop}[Survival copula of $\CnDnGn$]
\label{prop:barCnDnGn}
Let $\Gn=(G_r^{(n)})_{r\in[n]}$ satisfy Conditions~\ref{cond:marg} and~\ref{cond:unif}. Let $\bar D_n$ and $\barCnDnGn$ denote the survival copulas associated with $D_n$ and $\CnDnGn$, respectively. Then, for every $\bm u=(u_1,\dots,u_d)\in[0,1]^d$,
\begin{equation}
\label{eq:barCnDnGn}
\barCnDnGn(\bm u)=\frac1n\sum_{i=1}^n\bar D_n\left(1-G_{R_{n,i1}}^{(n)}(1-u_1),\dots,1-G_{R_{n,id}}^{(n)}(1-u_d)\right).
\end{equation}
\end{prop}

The previous result suggests that $\barCnDnGn$ in~\eqref{eq:barCnDnGn} is (an estimator of $\bar C$) of the same nature as $\CnDnGn$ in~\eqref{eq:CnDnGn}. To state this formally, we introduce the following additional notation. Given a continuous univariate d.f.\ $K$ with support included in $[0,1]$, we denote by $\tilde K$ its reflected d.f.\ defined by
\begin{equation}
  \label{eq:reflected}
  \tilde K(x):=
  \begin{cases}
0, & x<0,\\
1-K(1-x), & x\in[0,1],\\
1, & x>1.
\end{cases}
\end{equation}
Note that the graph of $\tilde K$ is merely obtained from the graph of $K$ by symmetry with respect to the point $(1/2, 1/2)$. As we continue, given a family $\Gn = (G_r^{(n)})_{r\in[n]}$, the corresponding reflected family is simply defined by $\tildeGn := \big(\tilde G_r^{(n)} \big)_{r\in[n]}$. Given a family $\Gn$, we also define its order reversed family by $\Gn_\leftarrow = \big( G_{n + 1 -r}^{(n)} \big)_{r\in[n]}$. Furthermore, in the sequel, we use the subscript $-n$ to indicate that the corresponding quantity depends on the ``negated data'' $- \Xc_n$. For instance, $R_{-n, ij}$, $i\in[n]$, $j\in[d]$, are thus the ranks obtained from $-\Xc_n$. Note in passing that it is well-known and easy to verify that $R_{-n,ij} = n + 1 - R_{n,ij}$, $i\in[n]$, $j\in[d]$.

We then have the following representation of the survival copula of $\CnDnGn$ proven in~\ref{proofs:tc}.

\begin{prop}[Representation of the survival copula of $\CnDnGn$]
\label{prop:barCnDnGntilde}
Let $\Gn$ be a family of univariate d.f.s satisfying Conditions~\ref{cond:marg} and~\ref{cond:unif}. Then, $\tildeGn_\leftarrow$ also satisfies Conditions~\ref{cond:marg} and~\ref{cond:unif}. Furthermore, $\barCnDnGn = C_{-n}^{\sss{\bar D_n, \tildeGn_\leftarrow}}$. 
\end{prop}

\subsection{Upper tail copula of $\CnDnGn$}

In view of Proposition~\ref{prop:barCnDnGntilde}, no additional theory is needed to obtain the upper tail copula of $\CnDnGn$. The lower tail result stated in Theorem~\ref{thm:ltc:CnDnGn} can actually be applied directly to $\barCnDnGn = C_{-n}^{\sss{\bar D_n, \tildeGn_\leftarrow}}$.

To express the resulting formula directly in terms of the initial family of d.f.s $\Gn$, we consider the following analog of Condition~\ref{cond:lts} describing the first-order behavior of the $G_r^{(n)}$ as $u \uparrow 1$. 

\begin{cond}[Upper first-order tail scaling for the d.f.s in $\Gn$]
\label{cond:uts}
For every $r\in[n]$, there exists a constant $\upsilon_r^{(n)}$ such that
\begin{equation*}
\label{eq:uts}
\lim_{u \uparrow 1} \frac{1-G_r^{(n)}(u)}{1 - u} = \lim_{u \downarrow 0} \frac{1-G_r^{(n)}(1-u)}{u} = \upsilon_r^{(n)}.
\end{equation*}
\end{cond}




We can then state the following corollary of Theorem~\ref{thm:ltc:CnDnGn}. Its proof is given in~\ref{proofs:tc}.

\begin{cor}[Upper tail copula of $\CnDnGn$]
\label{cor:utc:CnDnGn}
Let $\Gn = \big(G_r^{(n)} \big)_{r\in[n]}$ satisfy Conditions~\ref{cond:marg}, \ref{cond:unif} and~\ref{cond:uts} and assume that the upper tail copula $\Utc_{D_n}$ of $D_n$ exists. Then the upper tail copula of $\CnDnGn$ exists and is given by 
\begin{equation*}
\label{eq:utc:CnDnGn}
\Utc_{\CnDnGn}(\bm x) = \frac{1}{n} \sum_{i=1}^n \Utc_{D_n}\left(\upsilon_{R_{n,i1}}^{(n)} x_1, \dots, \upsilon_{R_{n,id}}^{(n)} x_d \right),\qquad \bm x\in \Eb_d.
\end{equation*}
\end{cor}

The following result is an immediate consequence of Definition~\ref{defn:tdc}, Lemma~\ref{lem:coord:inf} and Corollary~\ref{cor:utc:CnDnGn}.

\begin{cor}[Upper tail dependence coefficients of $\CnDnGn$]
Under the assumptions of Corollary~\ref{cor:utc:CnDnGn}, for any $K \subseteq [d]$ with $|K| \ge 2$,
\begin{equation*}
\label{eq:utdc:CnDnGn}
\Upsilon_{\CnDnGn}^{(K)} = \frac1n\sum_{i=1}^n \Utc_{D_n}^{(K)}\left( \left(\upsilon_{R_{n,ij}}^{(n)} \right)_{j \in K} \right).
\end{equation*}
In particular, when $d=2$, the upper tail dependence coefficient of $\CnDnGn$ is
\begin{equation*}
\label{eq:utdc:CnDnGn:2}
\Upsilon_{\CnDnGn}=\frac1n\sum_{i=1}^n \Utc_{D_n} \left(\upsilon_{R_{n,i1}}^{(n)},\upsilon_{R_{n,i2}}^{(n)}\right).
\end{equation*}
\end{cor}

\subsection{Simplification under reflection and order reversal}

We now introduce an additional condition on the univariate d.f.s in $\Gn$ under which their lower and upper boundary behaviors in Conditions~\ref{cond:lts} and~\ref{cond:uts} are directly related.

\begin{cond}[Reflection and order reversal of the d.f.s in $\Gn$]
\label{cond:sym}
The family of univariate d.f.s $\Gn = \big( G_r^{(n)} \big)_{r\in[n]}$ is such that, for any $r \in [n]$ and $u \in [0,1]$,
\begin{equation*}
\label{eq:sym}
G_r^{(n)}(u) = 1 - G_{n+1-r}^{(n)}(1-u).
\end{equation*}
\end{cond}

  \begin{remark}
  Assume that $\Gn$ satisfies Conditions~\ref{cond:marg} and~\ref{cond:unif}. By Proposition~\ref{prop:cont}, for any $r \in [n]$, $G_r^{(n)}$ is then a continuous d.f.\ so that it is meaningful to consider its reflection $\tilde G_r^{(n)}$ generically defined by~\eqref{eq:reflected}. Some thought next reveals that saying that $\Gn$ satisfies Condition~\ref{cond:sym} is equivalent to saying that $\tildeGn_\leftarrow = \Gn$.
\end{remark}

The following result is an immediate corollary of Proposition~\ref{prop:barCnDnGn}.

\begin{cor}
  Let $\Gn = \big( G_r^{(n)} \big)_{r\in[n]}$ satisfy Conditions~\ref{cond:marg}, \ref{cond:unif} and~\ref{cond:sym}. Then, 
\begin{equation*}
\label{eq:barCnDnGn:sym}
\barCnDnGn(\bm u)=\frac1n\sum_{i=1}^n\bar D_n\left(G_{R_{-n,i1}}^{(n)}(u_1),\dots,G_{R_{-n,id}}^{(n)}(u_d)\right), \qquad \bm u \in [0,1]^d.
\end{equation*}
\end{cor}

The following result, proven in~\ref{proofs:tc}, provides an equivalent characterization of Condition~\ref{cond:sym} under Conditions~\ref{cond:marg} and~\ref{cond:unif}.

\begin{prop}[Equivalent characterization of Condition~\ref{cond:sym}]
  \label{prop:sym:w}
  Let $\Gn$ be a family of univariate d.f.s satisfying Conditions~\ref{cond:marg} and~\ref{cond:unif}, and let $(w_u^{(n)})_{u \in [0,1]}$ be the family of p.m.f.s on $\{0,1/n,\ldots,1\}$ defined via~\eqref{eq:pin} and~\eqref{eq:wun}. Then, $\Gn$ satisfies Condition~\ref{cond:sym} if and only if, for any $i \in \{0,\dots,n\}$ and $u \in [0,1]$, $w^{(n)}_u(i/n) = w^{(n)}_{1 - u}(1 - i/n)$.
\end{prop}

The following result is then a consequence of Proposition~\ref{prop:constr:Gr}, Remark~\ref{rem:wun} and the previous result.

\begin{cor}[Construction of univariate d.f.s via discrete distributions]
  \label{cor:w:sym}
  Let $(\tilde w_u^{(n)})_{u \in [0,1]}$ be an uncountable family of p.m.f.s of distributions supported on $\{0,1/n,\ldots,1\}$ such that, for any $0 \leq u \leq v \leq 1$ and $r \in [n]$, \eqref{eq:sto} and~\eqref{eq:w:expect} hold. Assume furthermore that, for any $i \in \{0,\dots,n\}$ and $u \in [0,1]$, $\tilde w_u^{(n)}(i/n) = \tilde w_{1 - u}^{(n)}(1 - i/n)$. Then the family $\Gn = \big( G_r^{(n)} \big)_{r\in[n]}$ with $G_r^{(n)}$ defined by~\eqref{eq:Gr:tildew} is a family of continuous univariate d.f.s that satisfies Conditions~\ref{cond:marg}, \ref{cond:unif} and~\ref{cond:sym}.
\end{cor}

The following application of the previous result is proven in~\ref{proofs:tc}.

\begin{cor}[The families $\Bn$ and $\Bn_\rho$ satisfy Condition~\ref{cond:sym}]
  \label{cor:Bn:rho:sym}
  The families of univariate d.f.s $\Bn$ and $\Bn_\rho$ constructed in Sections~\ref{sec:bin} and~\ref{sec:bb}, respectively, also satisfy Condition~\ref{cond:sym}.
\end{cor}

The following corollary, proven in~\ref{proofs:tc}, shows that, unsurprisingly, Condition~\ref{cond:uts} is implied by Conditions~\ref{cond:lts} and~\ref{cond:sym}.

\begin{cor}[Upper tail scaling under Conditions~\ref{cond:lts} and~\ref{cond:sym}]
\label{cor:tss}
Assume that the family of univariate d.f.s $\Gn = \big(G_r^{(n)}\big)_{r \in [n]}$ satisfies Conditions~\ref{cond:lts} and~\ref{cond:sym}. Then it also satisfies Condition~\ref{cond:uts} with $\upsilon_r^{(n)} = \lambda_{n+1-r}^{(n)}$, $r\in[n]$.
\end{cor}

The following result is then an immediate consequence of Corollary~\ref{cor:utc:CnDnGn}, Corollary~\ref{cor:tss} and Theorem~\ref{thm:ltc:CnDnGn}.

\begin{cor}[Upper tail copula of $\CnDnGn$ under Condition~\ref{cond:sym}]
  \label{cor:utc:CnDnGn:sym}
  Let $\Gn=(G_r^{(n)})_{r \in [n]}$ satisfy Conditions~\ref{cond:marg}, \ref{cond:unif}, \ref{cond:lts} and~\ref{cond:sym} and assume that the upper tail copula $\Utc_{D_n}$ of $D_n$ exists. Then the upper tail copula of $\CnDnGn$ exists and is given by 
\begin{equation*}
\label{eq:utc:CnDnGn:sym}
\Utc_{\CnDnGn}(\bm x)  = \frac{1}{n} \sum_{i=1}^n \Utc_{D_n}\left(\lambda_{R_{-n,i1}}^{(n)} x_1, \dots, \lambda_{R_{-n,id}}^{(n)} x_d \right) = \Ltc_{C_{-n}^{\sss{\bar D_n,\Gn}}}(\bm x),\qquad \bm x\in \Eb_d.
\end{equation*}
Consequently, for any $K \subseteq [d]$ with $|K| \ge 2$,
\begin{equation*}
\label{eq:utdc:CnDnGn:sym}
\Upsilon_{\CnDnGn}^{(K)} = \frac1n\sum_{i=1}^n \Utc_{D_n}^{(K)}\left( \left(\lambda_{R_{-n,ij}}^{(n)} \right)_{j \in K} \right).
\end{equation*}
In particular, when $d=2$, the upper tail dependence coefficient of $\CnDnGn$ is
\begin{equation*}
\label{eq:utdc:CnDnGn:2:sym}
\Upsilon_{\CnDnGn}=\frac1n\sum_{i=1}^n \Utc_{D_n} \left(\lambda_{R_{-n,i1}}^{(n)},\lambda_{R_{-n,i2}}^{(n)}\right).
\end{equation*}
\end{cor}


\subsection{A point-mass characterization of lower tail scaling}

For families of univariate d.f.s $\Gn = (G_r^{(n)})_{r \in [n]}$ constructed using~\eqref{eq:Gr:tildew} in Proposition~\ref{prop:constr:Gr}, the lower tail scaling of $G_r^{(n)}$ can be conveniently inferred from the following condition on the generating family of p.m.f.s $(\tilde w_u^{(n)})_{u \in [0,1]}$.

\begin{cond}[Point masses condition]
  \label{cond:dps}
  Let $(\tilde w_u^{(n)})_{u \in [0,1]}$ be an uncountable family of p.m.f.s of distributions supported on $\{0,1/n,\ldots,1\}$ such that, for any $r \in [n]$, 
\begin{equation}
\label{eq:dps}
\lim_{u \downarrow 0} u^{-1} \tilde w_u^{(n)}\left(\frac{r}{n}\right) = a_r^{(n)},
\end{equation}
for some constant $a_r^{(n)}$.
\end{cond}

We can then state the following lemma proven in~\ref{proofs:tc}.

\begin{lem}[Point masses and lower tail scaling]
  \label{lem:pm:lts}
  Let $\Gn = (G_r^{(n)})_{r \in [n]}$ be a family of univariate d.f.s constructed as in Proposition~\ref{prop:constr:Gr} using an uncountable family of p.m.f.s $(\tilde w_u^{(n)})_{u \in [0,1]}$ satisfying Condition~\ref{cond:dps}. Then $\Gn$ satisfies Condition~\ref{cond:lts} with
\begin{equation}
\label{eq:lambda-from-pointmasses}
\lambda_r^{(n)} = \sum_{i=r}^n a_i^{(n)}, \qquad r\in[n].
\end{equation}
Conversely, if $\Gn$ satisfies Condition~\ref{cond:lts}, then $(\tilde w_u^{(n)})_{u \in [0,1]}$ satisfies Condition~\ref{cond:dps} with
\begin{equation}
\label{eq:pointmasses-from-lambda}
a_r^{(n)} = \lambda_r^{(n)}-\lambda_{r+1}^{(n)}, \qquad r\in[n],
\end{equation}
with the convention that $\lambda_{n+1}^{(n)}:=0$.
\end{lem}

We shall now apply Lemma~\ref{lem:pm:lts} as well as Corollaries~\ref{cor:Bn:rho:sym} and~\ref{cor:tss} to derive the lower and upper tail scaling for the families of univariate d.f.s $\Bn$ and $\Bn_\rho$ constructed in Sections~\ref{sec:bin} and~\ref{sec:bb}, respectively. The following result is proven in~\ref{proofs:tc}.


\begin{prop}[Tail scaling for the family $\Bn$]
\label{prop:bts}
The family of univariate d.f.s $\Bn$ defined in Section~\ref{sec:bin} satisfies Condition~\ref{cond:lts} with
\begin{equation}
\label{eq:bin-lambda}
\lambda_r^{(n)}= \begin{cases}
  n, & r=1,\\
  0, & r \in \{2,\dots,n\},
\end{cases}
\end{equation}
and Condition~\ref{cond:uts} with
\begin{equation}
\label{eq:binomial-upsilon}
\upsilon_r^{(n)} = \lambda_{n+1-r}^{(n)} =
\begin{cases}
  0, & r \in [n-1], \\
  n, & r=n.
\end{cases}
\end{equation}
\end{prop}

Given $\rho \in (1,n)$, consider next the family of univariate d.f.s $\Bn_\rho = \big( F_{\rho,r}^{(n)} \big)_{r \in [n]}$ where, for any $r \in [n]$, $F_{\rho,r}^{(n)}$, given in \eqref{eq:Fr:bb}, is constructed via~\eqref{eq:Gr:tildew} using $b_{\rho,u}^{(n)}$ in~\eqref{eq:brhoun}. The following result is proven in~\ref{proofs:tc}.

\begin{prop}[Tail scaling for the family $\Bn_\rho$]
\label{prop:bbts}
Let $\rho\in(1,n)$. The family of univariate d.f.s $\Bn_\rho$ defined in Section~\ref{sec:bb} satisfies Condition~\ref{cond:lts} with
\begin{equation}
\label{eq:bb:lambda}
\lambda_{\rho,r}^{(n)} = c_\rho\sum_{i=r}^n\binom n i B\left(i,n-i+c_\rho\right),\qquad r\in[n],
\end{equation}
and Condition~\ref{cond:uts} with $\upsilon_{\rho,r}^{(n)} = \lambda_{\rho,n+1-r}^{(n)}$. In addition, $\lambda_{\rho,1}^{(n)} = \upsilon_{\rho,n}^{(n)}>  \dots > \lambda_{\rho,n}^{(n)} = \upsilon_{\rho,1}^{(n)}>0$.
\end{prop}

\subsection{Tail dependence properties of $\CnDnBin$ and $\CnDnBB$}

We now specialize the preceding tail dependence results when the family of univariate d.f.s $\Gn$ is taken to be either the family $\Bn$ introduced in Section~\ref{sec:bin} or the family $\Bn_\rho$ introduced in Section~\ref{sec:bb}. The next result is proven in~\ref{proofs:tc}.

\begin{cor}[Lower and upper tail copulas of $\CnDnBin$]
\label{cor:tc:CnDnBin}
Suppose that $D_n$ admits a lower tail copula $\Ltc_{D_n}$. Then
\begin{equation}
  \label{eq:ltc:CnDnBin}
  \Ltc_{\CnDnBin}(\bm x) = n \Cn^{\sss (I(\bm x))}\left(\frac1n,\dots,\frac1n\right)\Ltc_{D_n}(\bm x),\qquad \bm x\in \Eb_d.
\end{equation}
Similarly, if $D_n$ admits an upper tail copula $\Utc_{D_n}$, then
\begin{equation}
  \label{eq:utc:CnDnBin}
  \Utc_{\CnDnBin}(\bm x)=n C_{-n}^{\sss (I(\bm x))}\left(\frac1n,\dots,\frac1n\right) \Utc_{D_n}(\bm x),\qquad \bm x \in \Eb_d.
\end{equation}
\end{cor}

The next result follows from the previous corollary, Definition~\ref{defn:tdc} and Lemma~\ref{lem:coord:inf}. 

\begin{cor}[Tail dependence coefficients of $\CnDnBin$]
\label{cor:binomial-tail-dependence}
For any $K\subseteq[d]$ with $|K|\ge2$,
\begin{equation*}
\Lambda^{(K)}_{\CnDnBin} = n\Cn^{(K)}\left(\frac1n,\dots,\frac1n\right) \Lambda^{(K)}_{D_n},
\end{equation*}
whenever the lower tail copula of $D_n$ exists. Likewise,
\begin{equation*}
\Upsilon^{(K)}_{\CnDnBin} = nC_{-n}^{(K)}\left(\frac1n,\dots,\frac1n\right) \Upsilon^{(K)}_{D_n},
\end{equation*}
whenever the upper tail copula of $D_n$ exists.
\end{cor}

\begin{remark}[Link with the bivariate formulas of \citet{YanCheWanWan15}]
  For $d = 2$, \citet{YanCheWanWan15} derived the tail dependence coefficients of so-called composite Bernstein copulas in their Theorem~2.2. Corollaries~\ref{cor:tc:CnDnBin} and~\ref{cor:binomial-tail-dependence} can be regarded as $d$-dimensional extensions of the aforementioned result to the empirical copula setting considered in this work.
\end{remark}

Notice that when $D_n=\Pi$, $\CnDnBin$ is the empirical beta copula $\Cnbeta$ defined in~\eqref{eq:ebc}. The lower and upper tail copulas of the independence copula $\Pi$ satisfy, for any $\bm x \in \Eb_d$,
$$
\Ltc_\Pi(\bm x)= \Utc_\Pi(\bm x) =
\begin{cases}
x_j, & \text{if } I(\bm x)=\{j\} \text{ for some } j \in [d],\\
0, & \text{if } |I(\bm x)|\ge2.
\end{cases}
$$
Combining this observation with Corollary~\ref{cor:tc:CnDnBin} yields the following result.

\begin{cor}[Tail copulas and dependence coefficients of the empirical beta copula]
\label{cor:td:ebc}
For any $\bm x \in \Eb_d$, 
$$
\Ltc_{\Cnbeta} (\bm x) = \Utc_{\Cnbeta} (\bm x) =
\begin{cases}
x_j, & \text{if } I(\bm x)=\{j\} \text{ for some } j \in [d],\\
0, & \text{if } |I(\bm x)|\ge2.
\end{cases}
$$
Consequently, for any $K \subseteq [d]$ with $|K|\ge2$, $\Lambda^{(K)}_{\Cnbeta}=\Upsilon^{(K)}_{\Cnbeta}=0$. 
\end{cor}

Next, we state the analog results when the family of d.f.s $\Gn$ is taken to be the family $\Bn_\rho$ defined in Section~\ref{sec:bb}. The following result is mostly a consequence of Proposition~\ref{prop:bbts}, Theorem~\ref{thm:ltc:CnDnGn} and Corollary~\ref{cor:utc:CnDnGn:sym}.

\begin{cor}[Lower and upper tail copulas of $\CnDnBB$]
\label{cor:tc:CnDnBB}
Let $\rho \in (1,n)$. Suppose that $D_n$ admits a lower tail copula $\Ltc_{D_n}$. Then
\begin{equation}
\label{eq:ltc:CnDnBB}
\Ltc_{\CnDnBB}(\bm x)=\frac1n\sum_{i=1}^n\Ltc_{D_n}\left(x_1\lambda_{\rho,R_{n,i1}}^{(n)},\dots,x_d\lambda_{\rho,R_{n,id}}^{(n)}\right),\qquad \bm x \in \Eb_d.
\end{equation}
Similarly, if $D_n$ admits an upper tail copula $\Utc_{D_n}$, then
\begin{equation}
\label{eq:utc:CnDnBB}
\Utc_{\CnDnBB}(\bm x)=\frac1n\sum_{i=1}^n\Utc_{D_n}\left(x_1\lambda_{\rho,n+1-R_{n,i1}}^{(n)},\dots,x_d\lambda_{\rho,n+1-R_{n,id}}^{(n)}\right), 
\qquad \bm x\in \Eb_d.
\end{equation} 
\end{cor}

Unlike for the family $\Bn$, when the family $\Bn_\rho$ is used, all the coefficients $\lambda_{\rho, 1}^{(n)},\dots,\lambda_{\rho, n}^{(n)}$ are strictly positive; see Proposition~\ref{prop:bbts}. Consequently, every multivariate rank vector contributes to the lower and upper tail copulas in \eqref{eq:ltc:CnDnBB} and \eqref{eq:utc:CnDnBB}, respectively. 

The next result follows from the previous corollary, Definition~\ref{defn:tdc} and Lemma~\ref{lem:coord:inf}.

\begin{cor}[Tail dependence coefficients of $\CnDnBB$]
  \label{cor:td:CnDnBB}
For any  $K\subseteq[d]$ with $|K|\ge 2$,
\begin{equation}
  \label{eq:ltd:CnDnBB}
\Lambda^{(K)}_{\CnDnBB}=\frac1n\sum_{i=1}^n \Ltc_{D_n}^{(K)}\left( \left(\lambda_{\rho,R_{n,ij}}^{(n)} \right)_{j\in K} \right),
\end{equation}
whenever the lower tail copula of $D_n$ exists. Likewise,
\begin{equation*}
\Upsilon^{(K)}_{\CnDnBB}=\frac1n\sum_{i=1}^n \Utc_{D_n}^{(K)} \left( \left(\lambda_{\rho,n+1-R_{n,ij}}^{(n)} \right)_{j\in K} \right),
\end{equation*}
whenever the upper tail copula of $D_n$ exists. 
\end{cor}

\begin{example}
  We conclude this section by examples of calculation of the lower tail dependence coefficients of the estimator $\CnDnBB$ in the bivariate case when $\rho = 4$. For $D_n$, we consider $\mathrm{Cl}_2$, the data independent bivariate Clayton copula with parameter $\theta = 2$. To carry out the calculations, one needs to combine~\eqref{eq:ltd:CnDnBB} with~\eqref{eq:bb:lambda} and the expression of the lower tail copula of the Clayton copula with parameter $\theta \in (0,\infty)$ \cite[see, e.g.,][]{ChaSeg09} which in the bivariate case is simply 
  $$
  \Ltc_{\mathrm{Cl}_\theta}(x_1,x_2) = (x_1^{-\theta} + x_2^{-\theta})^{-1/\theta}, \qquad (x_1,x_2) \in (0,\infty)^2.
  $$
We consider two possibilities for the data generating bivariate copula $C$: the Clayton copula with parameter 2 or the Gumbel--Hougaard copula with parameter 2 (in both cases, Kendall's tau is 0.5). Setting the random seed to 123 in the \textsf{R} \texttt{copula} package, we then generate in both scenarios one sample of size $n=50$ and compute~\eqref{eq:ltd:CnDnBB}. We find 0.5352429 and 0.2870544, respectively. To verify our calculations, we use the fact that an estimate of the lower tail dependence coefficient of a copula $E$ can be obtained by computing $E(t,t)/t$ for $t$ very small. With $t = 10^{-5}$, we find for our two instances of $C_n^{\sss{\mathrm{Cl}_2,\Bn_4}}$, 0.5352364 and 0.2870679, respectively. \qed
\end{example}

\section{Suggested instances of $\CnDnBB$ and their finite-sample behavior}\label{sec:num}

As mentioned at the end of Section~\ref{sec:bb}, the family $\Bn$ can be regarded as obtained by letting $\rho$ tend to 1 in the construction of the family $\Bn_\rho$. In this section, we thus consider the family $\Bn$ to be a particular case of the family $\Bn_\rho$ when $\rho= 1$, that is, $\Bn_1 := \Bn$. Next, from a practical perspective, we suggest to focus on the estimator $\CnDnBB$ for some $\rho \in [1,n)$. A natural question is then: how should $D_n$ and $\rho$ be chosen?

\subsection{On the choice of $D_n$ and $\rho$}

As already hinted at in Remarks~\ref{rem:yangetal} and~\ref{rem:subclass}, particular instances of the estimator $\CnDnBB$ were independently considered in \citet{YanCheWanWan15} and \citet{KojYi24}, respectively. Although the settings considered in the aforementioned references are different, the numerical investigations reported therein point to the same empirical principle: it seems advantageous to take $D_n$ to resemble the data-generating copula $C$ as much as possible. Specifically, in the bivariate case with $\rho = 1$, the experiments carried out in Sections~2.5 and~4 of \citet{YanCheWanWan15} show that choosing $D_n = C$ generally leads to the smallest approximation error among all the Bernstein-like estimators considered therein. The authors also find that taking $D_n$ to be a normal copula fitted to the data $\Xc_n$ gives an estimator that performs well when $C$ is unknown. In the bivariate and trivariate experiments reported in \citet[Sections~5.1 and~5.2]{KojYi24}, the integrated bias and integrated mean squared error of $\CnDnBB$ are similarly found to be smallest when $D_n$ is approximately equal to $C$.

As in a classical statistical setting $C$ is unknown, \citet{KojYi24} propose using the empirical beta copula $\Cnbeta$ (since the latter estimator is a copula) for $D_n$. Their experiments also indicate that increasing the ``spread'' of the univariate d.f.s $F_{\rho,r}^{(n)}$ in~\eqref{eq:Fr:bb} by considering $\rho > 1$ (see Figure~\ref{fig:Gnr}) can be beneficial. Specifically, in all the bivariate and trivariate scenarios used in their study, they empirically find that the estimator $\Cn^{\Cnbeta,\Bn_4}$ performs best among all considered estimators (among which is the empirical beta copula $\Cnbeta$) .

The choice $D_n = \Cnbeta$ suffers however from two limitations in the present context. First, for every finite sample, $\Cnbeta$ displays asymptotic independence in its joint tails (see Corollary~\ref{cor:td:ebc}). Corollary~\ref{cor:tc:CnDnBB} then immediately implies the same for $\Cn^{\Cnbeta,\Bn_4}$, and hence all its lower and upper tail dependence coefficients are zero. Second, as observed by \citet{KojYi24}, the use of the estimator $\Cn^{\sss{\Cnbeta,\Bn_4}}$ is particularly computationally costly because it relies on the empirical beta copula. Indeed, from~\eqref{eq:CnDnGn}, we see that evaluating $\CnDnGn$ at some $\bm u \in [0,1]^d$ will require $n$ evaluations of $D_n$. Each of these evaluations will require a pass on all the data $\Xc_n$ when $D_n = \Cnbeta$. Consequently, the complexity of one evaluation of $\Cn^{\sss{\Cnbeta,\Bn_4}}$ is $O(dn^2)$ compared to $O(dn)$ for the empirical beta copula for instance.

The above discussion suggests to use for $D_n$ a parametric estimator of the unknown copula $C$. Specifically, we shall assume that $C$ belongs to a parametric copula family $\{D_\theta : \theta \in \Theta\}$, that is, that there exists $\theta_0 \in \Theta$ such that $C = D_{\theta_0}$. An estimator of $C$ under the previous assumption is thus $\Dth$, where $\theta_n$ is an estimator of $\theta_0$. In the rest of this work, we shall only consider rank-based estimators $\theta_n$ of $\theta_0$ \citep[see, e.g.,][Section~4.1.2]{HofKojMaeYan18} which implies that the estimator $\Dth$ of $C$ is actually semiparametric. 

With the choice $D_n = \Dth$, we can hope to achieve the complexity $O(dn)$ for the resulting estimator $\CnDthBB$. Furthermore, from Corollaries~\ref{cor:tc:CnDnBB} and~\ref{cor:td:CnDnBB}, we immediately see that the tail dependence properties of $\CnDthBB$ will be in part determined by those of $\Dth$. In particular, upon choosing the family $\{D_\theta : \theta \in \Theta\}$ to exhibit tail dependence, we will obtain a nonparametric estimator of $C$ exhibiting finite-sample tail dependence, while still being first-order asymptotically equivalent to the classical empirical copula $\Cn$ in~\eqref{eq:ec} (see Proposition~\ref{prop:asym} and Remark~\ref{rem:var:cond:bb}). 

From a practical perspective, it is sensible to require that the parametric family $\{D_\theta : \theta \in \Theta\}$ be ``flexible'' (in the sense that it can potentially be fitted reasonably well to many data sets) and that it is not overly complex in terms of structure and number of parameters (so that its fitting and evaluation is reasonably simple and fast). This very naturally led us to consider the normal and the $t$ families. Specifically, as a proof of concept for the estimator $\CnDthBBf$, we propose to consider for $\{D_\theta : \theta \in \Theta\}$ either the $d$-dimensional normal copula family with $\Theta$ the set of $d \times d$ correlation matrices or the $d$-dimensional $t$ copula family parametrized by a $d \times d$ correlation matrix and a number of degrees of freedom parameter $df$. Under both choices for $\{D_\theta : \theta \in \Theta\}$, it is well-known that there exist several ways of estimating $\theta$ \citep[see, e.g.,][Chapter 4]{HofKojMaeYan18}. In the numerical experiments whose results are to be reported in next section, in the case of the normal family, for simplicity, we considered for $\theta_n$ the so-called method-of-moments estimator based on the inversion of the Kendall's tau correlation matrix \citep[see, e.g.,][Section 4.1.2]{HofKojMaeYan18}. In the case of the $t$ family, we considered the not unusual situation in which the degrees of freedom parameter $df$ is fixed to some pre-determined value by the practitioner and the correlation matrix is again estimated by the method-of-moments estimator based on the inversion of the Kendall's tau correlation matrix. Specifically, to clearly distinguish the fitted $t$ copula from the fitted normal copula, we set $df$ to 4. Such a value implies that the estimated $t$ copula can have strong tail dependence while the fitted normal copula has none. This substantial difference will allow us to empirically investigate whether the tail behavior of $\Dth$ influences the accuracy of the estimator $\CnDthBBf$ over the main body of the copula. As we continue, we will denote the two estimators under consideration by $\CnNBB$ and $\CntBB$, respectively.

Finally, note that in applications, the degrees of freedom parameter $df$ of the $t$ copula could be estimated from the available data for instance via maximum pseudo-likelihood or using the method of \cite{MasZee02}; see, e.g., Sections~4.1.2 and 4.1.3 in \cite{HofKojMaeYan18} and the references therein.

\subsection{Numerical experiments}

To evaluate the performance of the suggested instances of the estimator $\Cn^{\Dth,\Bn_\rho}$ as well as of some of their natural competitors, we considered the integrated mean squared error. Given an estimator $\hCn$ of $C$, the integrated mean squared error of $\hCn$ is defined by
\begin{equation*}
  \mathrm{IMSE}(\hCn) = \int_{[0,1]^d} \Ex \left[ \left( \hCn(\bm u) - C(\bm u) \right)^2 \right] \dd \bm u.
\end{equation*}
To estimate it, we used the ``trick'' put forward in \citet[Appendix~B]{SegSibTsu17} based on $10{,}000$ independent random samples of size $n$ from $C$. All the numerical experiments were carried out using the \textsf{R} statistical environment and its packages \texttt{copula} \citep{copula} and \texttt{extraDistr} \citep{extraDistr}.

As competitors to $\CnNBB$ and $\CntBB$, we considered:
\begin{itemize}

\item the empirical beta copula $\CnPiBin = \Cnbeta$;

\item $\CnCBin$, the oracle estimator based on the family $\Bn$ and on the data generating copula $C$; this estimator is an oracle estimator because it is not computable outside of an experimental setting as, obviously, $C$ is not known in a classical statistical setting; the experiments carried out in \cite{KojYi24} suggest that this estimator should be among the best estimators among those of the form $\CnDnBin$;

\item $\CnCBB$, the oracle estimator based on the family $\Bn_4$ and on the data generating copula $C$; the experiments carried out in \cite{KojYi24} suggest that this oracle estimator should be among the best estimators among those of the form $\CnDnBBf$ and, more generally, among all estimators of the form $\CnDnBB$  (in dimension two or three at least);

\item $\CnbetaBB$, the estimator using the family $\Bn_4$ of univariate d.f.s and the empirical beta copula for $D_n$ which was found to display the best performance overall in terms of integrated mean squared error in the bivariate and trivariate experiments of \cite{KojYi24}.

\end{itemize}

In all our numerical experiments, we set $d \in \{2, 3\}$ and $n \in \{20,30,\dots,100\}$. For the data generating copula $C$, we considered seven settings:
\begin{itemize}
\item Setting I: $C$ is the $d$-dimensional independence copula $\Pi$;
\item Setting II: $C$ is the $d$-dimensional Clayton, Gumbel--Hougaard, Frank, normal or $t_4$ copula whose bivariate margins have all a Kendall's tau of $\tau \in \{0.25, 0.5, 0.75, 0.9\}$;
\item Setting III: $C$ is the bivariate Frank, normal or $t_4$ copula with a Kendall's tau of $\tau \in \{-0.25, -0.5, -0.75, -0.9\}$;
\item Setting IV: $C$ is a non-exchangeable bivariate Khoudraji--Clayton copula with first shape parameter $s_1 \in \{0.4, 0.6,0.8\}$, second shape parameter $s_2 = 0.95$ and Clayton copula parameter equal to 6 (see Section 3.4.2 in \cite{HofKojMaeYan18} and Figure~3.19 therein in particular); such copulas exhibit various degrees of asymmetry (or nonexchangeability);

\item Setting V: following the experiments of \cite{SegSibTsu17}, $C$ is the trivariate $t_4$ copula with pairwise correlation parameters $\rho_{12} = -0.2$, $\rho_{13} = 0.5$ and $\rho_{23} = 0.4$;
\item Setting VI: $C$ is the trivariate nested Archimedean copula with Frank generators and with a Kendall's tau equal to 0.3 at the upper node and 0.6 at the lower node as in \cite{SegSibTsu17};
\item Setting VII: $C$ is the trivariate nested Archimedean copula with Frank generators and with a Kendall's tau equal to 0.5 at the upper node and 0.8 at the lower node as in \cite{KojYi24}; the latter model exhibits ``stronger dependence'' than the one in Setting VI.
\end{itemize}

\begin{figure}[!htbp]
  \begin{center}
    \includegraphics*[width=0.6\linewidth]{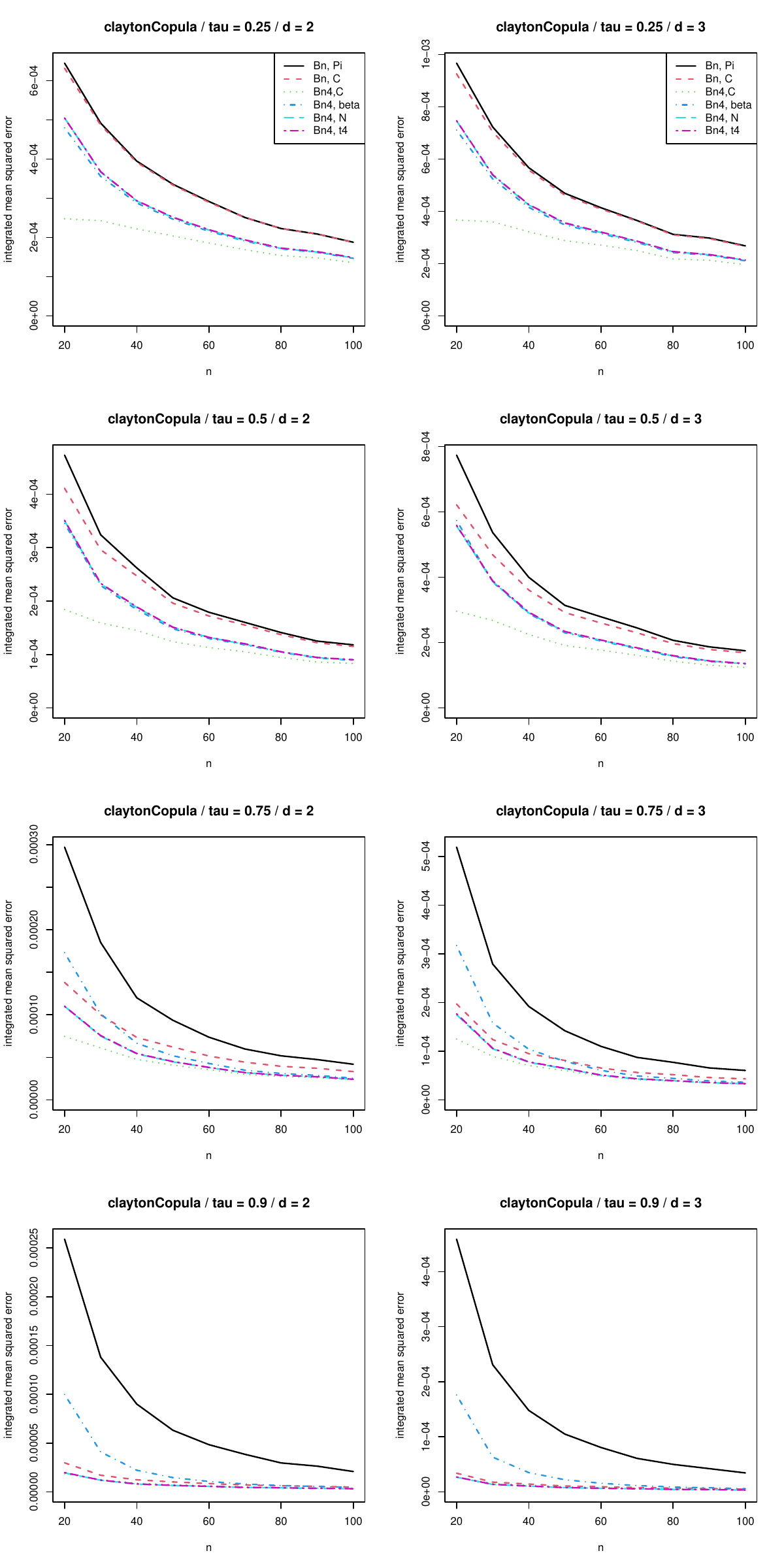}
    \caption{\label{fig:simple-positive} Estimated integrated mean squared errors against $n \in \{20,30, \dots, 100\}$ of the six estimators of $C$ for Setting II when the bivariate and trivariate Clayton family is used for data generation.}
\end{center}
\end{figure}

The integrated mean squared errors of all the considered estimators were plotted against $n \in \{20,30,\dots,100\}$ in all the settings above. The results for instance for Setting II when the bivariate and trivariate Clayton family is used for data generation are represented in Figure~\ref{fig:simple-positive}. Plots for the other families and other settings are not reported for the sake of a more compact presentation.

Our findings can be summarized as follows:
\begin{itemize} 

\item as expected, the oracle estimator $\CnCBB$ was always found to have the lowest integrated mean squared error among all considered estimators; this is consistent with the evidence in \citet{KojYi24} that $\rho=4$ is a good general smoothing choice (at least when $d \in \{2,3\}$) provided the copula $D_n$ is close to the data generating copula;

\item as expected, the unobservable estimator $\CnCBin$ always had a lower integrated mean squared error than $\CnPiBin$ (which is the empirical beta copula) confirming that even when using the (suboptimal) family $\Bn$, it seems always of interest to choose the copula $D_n$ close to the data generating copula;

\item the two considered estimators $\CnNBB$ and $\CntBB$ are indistinguishable in practice in terms of integrated mean squared error; this suggests that the tail dependence properties of the copula $D_n$ do not play an important role if the aim is to model the dependence well on the main bulk of the unit hypercube; 

\item in connection to the first and second bullet points, the empirical beta copula $\Cnbeta = \CnPiBin$ is competitive in terms of integrated mean squared error only if the data generating scenario is close to independence (but even in that case, it seems of practical interest to increase the amount of marginal smoothing by considering the family~$\Bn_4$);

\item the two suggested estimators $\CnNBB$ and $\CntBB$ show overall the best performance in terms of integrated mean squared error among all the non-oracle estimators; in particular, they are uniformly better than the empirical beta copula in all the considered data generating scenarios; they are comparable to the estimator $\CnbetaBB$ put forward in \cite{KojYi24} under weak dependence but perform substantially better than the latter in case of strong dependence.

\end{itemize}

\subsection{Numerical investigations of lower tail dependence}

\begin{figure}[!htbp]
  \begin{center}
    \includegraphics*[width=1\linewidth]{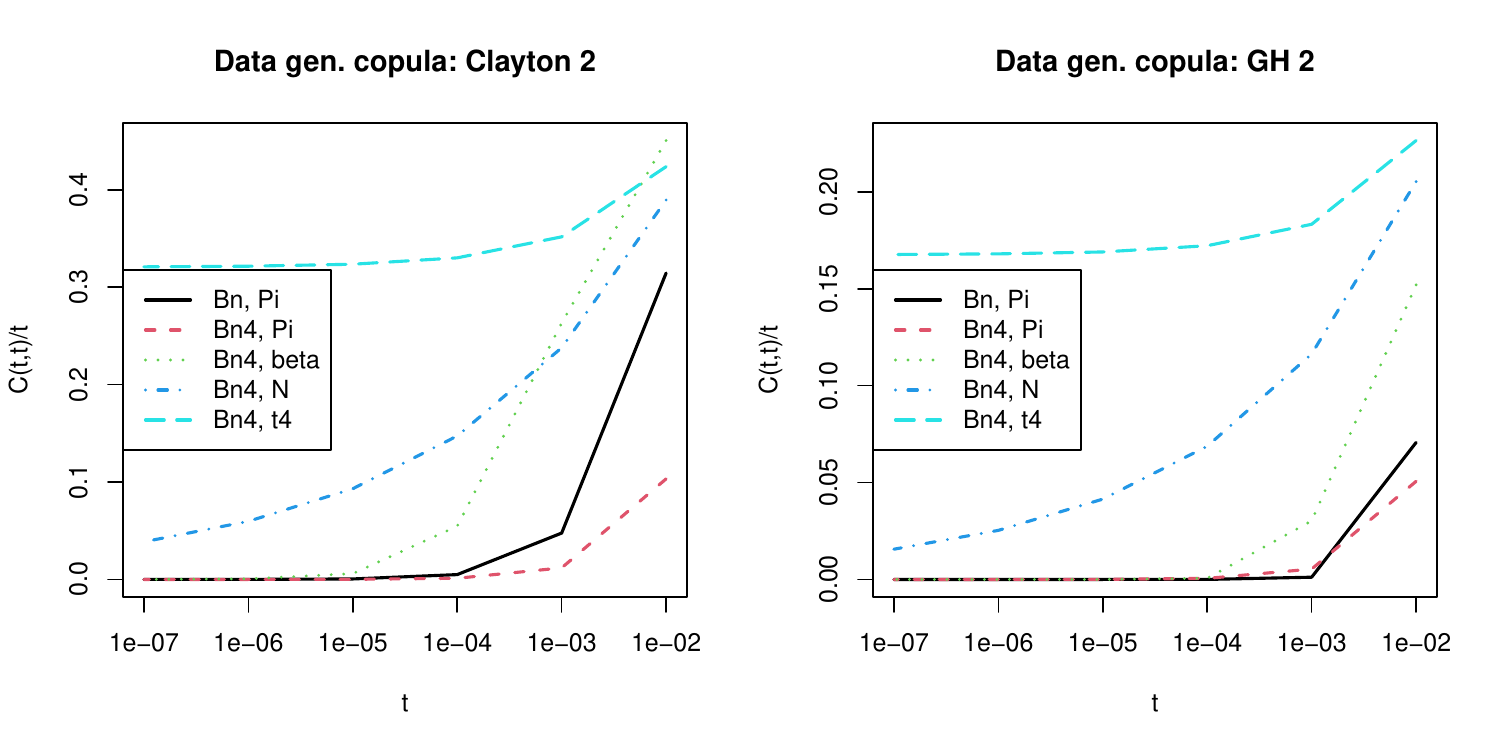}
    \caption{\label{fig:comparison}
    	Values of $\hat C_n(t,t)/t$ as a function of $t$ for the estimators $\CnPiBin$, $\CnPiBB$, $\CnbetaBB$, $\CnNBB$ and $\CntBB$, illustrating convergence toward their corresponding lower tail dependence coefficient.}
\end{center}
\end{figure}

We now briefly empirically illustrate the tail dependence behavior of the non-oracle estimators considered in the previous subsection. Specifically, given a sample of size $n=50$ from the bivariate Clayton with parameter 2 or the bivariate Gumbel--Hougaard with parameter 2 and for $\hat C_n \in \{\CnPiBin, \CnPiBB, \CnbetaBB, \CnNBB,\CntBB\}$, we compute $\hat C_n(t,t)/t$ for $t \in \{10^{-7}, \dots, 10^{-2} \}$. The results are represented in Figure~\ref{fig:comparison} and confirm that among the considered estimators only the one for which $D_n$ is lower tail dependent displays lower tail dependence. In particular, neither the empirical beta copula nor the estimator $\CnbetaBB$ proposed by \cite{KojYi24} display lower tail dependence. Note that the aforementioned samples of size $n=50$ were generated using the random seed 123 in the \textsf{R} \texttt{copula} package.

\clearpage
\subsection{Real data illustration}

\begin{figure}[!htbp]
  \begin{center}
    \includegraphics*[width=0.8\linewidth]{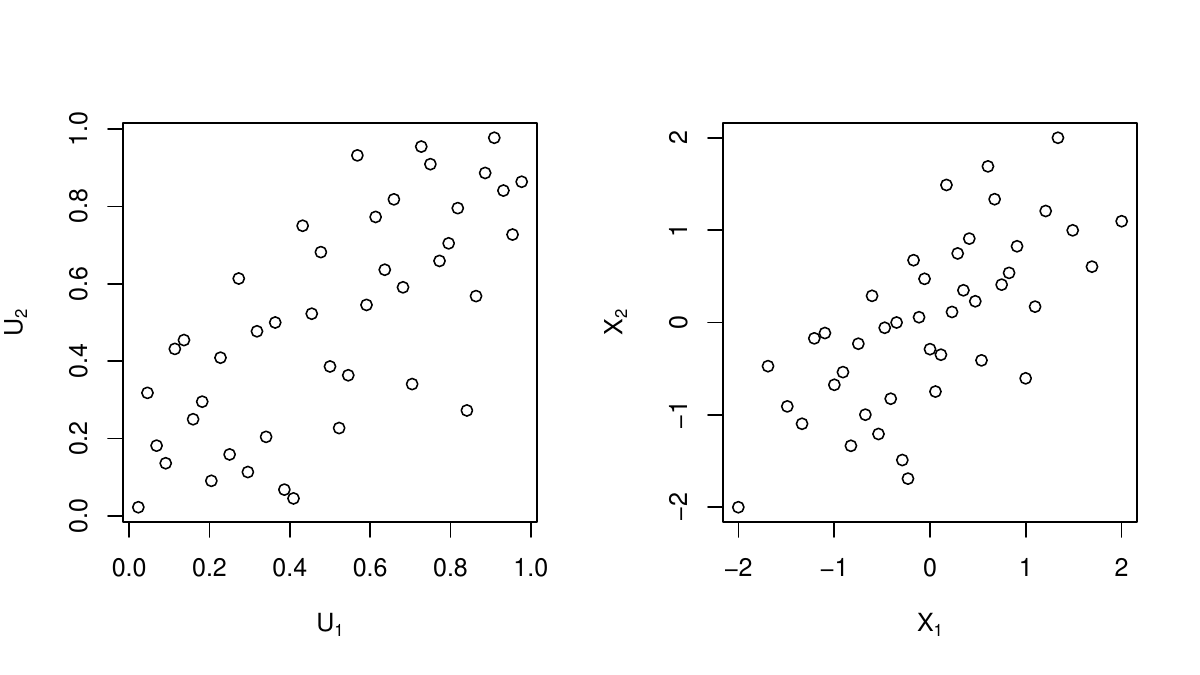}
    \caption{\label{fig:illus1} Left panel: scaled ranks computed from the $n = 43$ considered bivariate observations of daily log-returns for the Intel and Microsoft stocks; right panel: corresponding normal scores.}
\end{center}
\end{figure}
\begin{figure}[!htbp]
  \begin{center}
    \includegraphics*[width=0.8\linewidth]{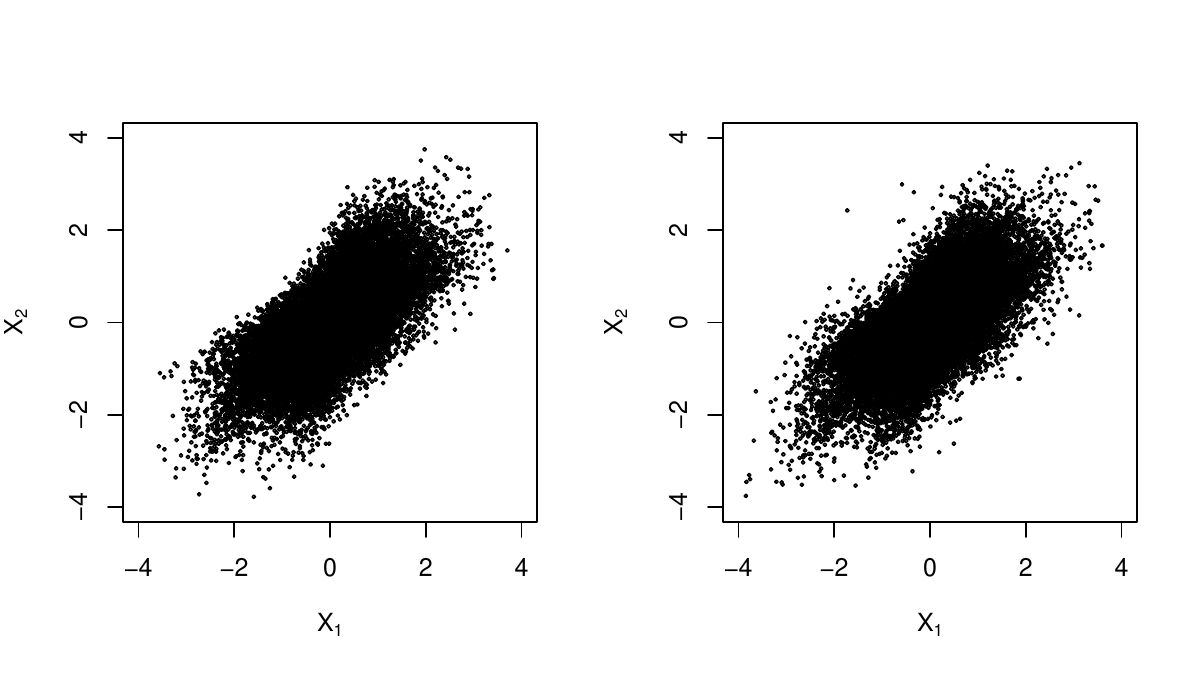}
    \caption{\label{fig:illus2} Normal scores computed from samples of size $N=20,000$ generated from $\CnNBB$ and $\CntBB$, respectively.}
\end{center}
\end{figure}

As a brief real data example, we consider the bivariate time series of daily log-returns for the Intel and Microsoft stocks for the period December 2nd 1996 -- January 31st 1997 (these data are for instance available in \textsf{R} \texttt{copula} package). Note that for the sake of simplicity we ignore the underlying weak serial dependence which is a stylized fact of financial time series and thus treat the $n = 43$ available bivariate observations as i.i.d.\ realizations of a random vector $(X_1, X_2)$. The scaled ranks $(R_{n,i1}/n,R_{n,i2}/n)$, $i \in [n]$, computed from the available data are represented in the left panel of Figure~\ref{fig:illus1}. To better focus on the tail behavior, it is customary to marginally transform these scaled ranks by the quantile transformation based on the standard normal distribution \citep[see, e.g.,][]{Joe14}. These so-called normal scores are given in the right panel of Figure~\ref{fig:illus1}. As expected, it appears very difficult to infer a clear tail behavior from Figure~\ref{fig:illus1} because of the small value of~$n$. We then generate samples of size $20,000$ from the nonparametric estimators $\CnNBB$ and $\CntBB$ computed from the data 
using Algorithm~\ref{algo:sampling} and transform the data marginally by applying the quantile transformation based on the standard normal distribution. Corresponding scatterplots are represented in the left and right panels of Figure~\ref{fig:illus2}, respectively. As expected, we see that the use of $\CntBB$ seems to lead to an increased tail dependence (particularly in the lower tail) compared to the use $\CnNBB$. To confirm these impressions, we compute $\CnNBB(t,t)/t$ and $\CntBB(t,t)/t$ for $t = 10^{-5}$ and obtain 0.06360044 and 0.2267029, respectively. Adapting the previous calculations to the upper tail by considering the negated data instead, we find 0.03609818 and 0.1268897, respectively. This small real data example illustrates the influence of the choice of the copula $D_n$ on the tail behavior of estimators of the form $\CnDnGn$ in~\eqref{eq:CnDnGn}. One can in particular easily infer the influence of the choice of $D_n$ in a risk measure estimation context.

\clearpage
\section{Concluding remarks}
\label{sec:concl}

To account for joint tail dependence in applications involving risk estimation, it is classical to rely on parametric copula estimators \cite[see, e.g.,][]{McNFreEmb15}. The results obtained in this work pave the way for the use of rank-based nonparametric estimators in such applications. To illustrate the previous point, let us list the potential advantages of the subclass of estimators $\CnDthBB$ put forward in Section~\ref{sec:num}: (i) their asymptotic validity does not rely on the validity of a (parametric) hypothesis; (ii) the estimators are rank-based, that is, margin-free \citep[which is a desirable property in a copula estimation context; see, e.g.,][Chapter~4]{HofKojMaeYan18}; (iii) the estimators are genuine copulas and can be easily sampled from using Algorithm~\ref{algo:sampling};  (iv) upon choosing a ``flexible'' family $\{D_\theta: \theta \in \Theta\}$ exhibiting tail dependence, one can construct estimators with nontrivial tail dependence and good finite-sample performance; (v) the computational cost of the estimators depends on the cost of evaluation of $\Dth$ (the simpler the family $\{D_\theta: \theta \in \Theta\}$, the lower the cost).

We conclude this work with three brief remarks on possible extensions:
\begin{itemize}

\item We provided theoretical results on the tail behavior of the estimator $\CnDnGn$ for every fixed sample size $n$. The study of the asymptotic behavior of $\Ltc_{\CnDnGn}$, $\Utc_{\CnDnGn}$, $\Lambda^{(K)}_{\CnDnGn}$, or $\Upsilon^{(K)}_{\CnDnGn}$, as the sample size $n$ grows to infinity, will be the subject of future investigations.
  
\item  The proposed construction could also be extended to obtain copula density estimators. 
The latter will also be the subject of future work.

\item Outside of a copula estimator building context, the techniques used in this work could be used to study the tail behavior of related copula constructions such as the multivariate composite copulas of \citet{XieFanYanBu22}. 
  

\end{itemize}

\appendix
\renewcommand{\theprop}{\Alph{section}.\arabic{prop}}

\section{Proofs of Section~\ref{sec:smooth}}
\label{proofs:smooth}

\begin{proof}[Proof of Proposition~\ref{prop:mixture}]
  Fix $i \in \{1, \dots, n\}$. Since $D_n$ is a copula and $G_{R_{n,i1}}^{(n)},\dots,G_{R_{n,id}}^{(n)}$ are univariate d.f.s, an immediate consequence of the work of \cite{Skl59} \citep[see, e.g.,][Theorem 2.3.1]{HofKojMaeYan18} is that the function from $\R^d$ to $[0,1]$ 
  $$
  \bm x \mapsto D_n\left(G_{R_{n,i1}}^{(n)}(x_1),\dots,G_{R_{n,id}}^{(n)}(x_d) \right)
  $$
  is a $d$-dimensional d.f. Then, the function from $\R^d$ to $[0,1]$ 
  $$
  \bm x \mapsto \frac 1n \sum_{i=1}^n D_n\left(G_{R_{n,i1}}^{(n)}(x_1),\dots,G_{R_{n,id}}^{(n)}(x_d) \right)
  $$
  is a $d$-dimensional d.f. (since it is a mixture of $d$-dimensional d.f.s) so that $\CnDnGn$ in~\eqref{eq:CnDnGn} is indeed the restriction to $[0,1]^d$ of a $d$-dimensional d.f. 
\end{proof}

\begin{proof}[Proof of Proposition~\ref{prop:cont}]
  Fix $r \in [n]$. Since $G_r^{(n)}$ is by assumption a d.f., we just need to show that it is left-continuous. From the support assumption in Condition~\ref{cond:marg}, we know that $G_r^{(n)}(x) = 0$ for all $x < 0$ and that $G_r^{(n)}(x) = 1$ for all $x \geq 1$. It thus remains to verify that $G_r^{(n)}$ is left-continuous on $[0,1]$. Fix $u_0 \in (0,1]$. By increasingness of d.f.s, for any $s \in [n]$ and $0 \leq u \leq u_0$, $G_s^{(n)}(u) \leq G_s^{(n)}(u_0)$ so that
\begin{align*}
0 \leq G_r^{(n)}(u_0) - G_r^{(n)}(u) &\le \sum_{s=1}^n \left( G_s^{(n)}(u_0) - G_s^{(n)}(u) \right) = n(u_0 - u),
\end{align*}
where the last equality follows from~\eqref{eq:unif}. Letting $u\uparrow u_0$ shows that $G_r^{(n)}$ is left-continuous at $u_0 \in (0,1]$. Fix now $u_0 = 0$. From~\eqref{eq:unif}, we have that $\sum_{s=1}^n G^{(n)}_s(0) = 0$. As all the summands are nonnegative, we obtain that $G^{(n)}_s(0) = 0$ for all $s \in [n]$. Since, as noted above, $G_r^{(n)}(x) = 0$ for all $x < 0$, we obtain that $G_r^{(n)}$ is left-continuous at zero.
\end{proof}

\begin{proof}[Proof of Proposition~\ref{prop:GrW}]
Combining~\eqref{eq:Grsurv} with \eqref{eq:Wcu} and~\eqref{eq:marg:smooth}, we immediately obtain that, for any $r \in [n]$ and $u \in [0,1]$,
\begin{align*}
  G_r^{(n)}(u) = \Pr \left(W_u^{(n)} \geq \frac{r}{n} \right) = \Ex\left[ \1\left( \frac{r}{n} \leq W_u^{(n)} \right) \right].
\end{align*}
\end{proof}

\begin{proof}[Proof of Proposition~\ref{prop:constr:Gr}]
From the first assumption made on $(\tilde w_u^{(n)})_{u \in [0,1]}$ (see~\eqref{eq:sto}), we immediately have that the functions $G_r^{(n)}$, $r \in [n]$, are increasing. From~\eqref{eq:Gr:tildew}, we further obtain that, for any $u \in [0,1]$, 
\begin{equation}
  \label{eq:diff:tilde:G}
  G_n^{(n)}(u) = \tilde w_u^{(n)} (1), \qquad \text{and} \qquad G_{i}^{(n)}(u) - G_{i+1}^{(n)}(u) =   \tilde w_u^{(n)} \left( \frac{i}{n} \right), \qquad i \in [n-1]. 
\end{equation}
Then, for any $u \in [0,1]$,
$$
\sum_{i=0}^n \frac i n  \tilde w_u^{(n)} \left( \frac{i}{n} \right) = \sum_{i=1}^{n-1} \frac i n  \left( G_{i}^{(n)}(u) - G_{i+1}^{(n)}(u) \right) + G_n^{(n)}(u) = \frac 1 n \sum_{i=1}^n G_i^{(n)}(u),
$$
so that~\eqref{eq:w:expect} can be rewritten as
\begin{equation}
  \label{eq:unif:tilde:G}
  \frac 1 n \sum_{i=1}^n G_i^{(n)}(u) = u.
\end{equation}
Using the fact that, from~\eqref{eq:Gr:tildew}, for any $i \in [n]$ and $u \in [0,1]$, $0 \leq G_i^{(n)}(u) \leq 1$ as well as~\eqref{eq:unif:tilde:G} with $u \in \{0,1\}$, we obtain that $G_i^{(n)}(0) = 0$ and  $G_i^{(n)}(1) = 1$ for all $i \in [n]$.

Fix $r \in [n]$ and let us show that $G_r^{(n)}$ is continuous on $[0,1]$. By increasingness of the $G_s^{(n)}$, $s \in [n]$, for any $s \in [n]$ and $0 \leq u \leq v \leq 1$, $G_s^{(n)}(u) \leq G_s^{(n)}(v)$ so that
\begin{align*}
0 \leq G_r^{(n)}(v) - G_r^{(n)}(u) &\le \sum_{s=1}^n \left( G_s^{(n)}(v) - G_s^{(n)}(u) \right) = n(v - u),
\end{align*}
where the last equality follows from~\eqref{eq:unif:tilde:G}. The previous display implies that $G_r^{(n)}$ is both left- and right-continuous on $[0,1]$.

The previous findings imply that the functions $G_1^{(n)}, \dots,G_n^{(n)}$ are continuous univariate d.f.s whose supports are included in $[0,1]$. Furthermore, in addition to~\eqref{eq:diff:tilde:G}, we also have that, for any $u \in [0,1]$, $1 - G_{1}^{(n)}(u) =\tilde w_u^{(n)} (0)$. Since, for any $u \in [0,1]$, $\big( \tilde w_u^{(n)}(i/n) \big)_{i \in \{0,\dots,n\}}$ is a probability vector, it follows that, for any $u \in [0,1]$,
$$
1 \ge G_1^{(n)}(u) \ge \dots \ge G_{n}^{(n)}(u) \ge 0,
$$
which implies that $\Gn$ satisfies Condition~\ref{cond:marg}. The fact that $\Gn$ also satisfies Condition~\ref{cond:unif} immediately follows from~\eqref{eq:unif:tilde:G}. 
\end{proof}

\begin{proof}[Proof of Proposition~\ref{prop:smooth}] 
  Fix $\bm u\in[0,1]^d$ and let $W_{n, \bm u,1}, \dots, W_{n, \bm u,d}$ be the $d$ components of $\bm W_{n, \bm u}$. 
From~\eqref{eq:barWcu} and the construction of the $d$-dimensional smoothing stochastic process in~\eqref{eq:smooth:stoch}, we have that, for any $\bm x\in\R^d$,
$$
\Pr\left(W_{n, \bm u,1} > x_1, \dots, W_{n, \bm u,d} > x_d \mid \sigma(\Xc_n) \right) = D_n \left(\bar\Wc_{u_1}^{(n)}(x_1),\dots,\bar\Wc_{u_d}^{(n)}(x_d)\right).
$$
Furthermore, since $\bm W_{n,\bm u}$ takes its values in $\{0,1/n,\dots,1\}^d$, for any $(r_1,\dots,r_d)\in[n]^d$,
\begin{align*}
&\Pr\left(W_{n, \bm u,1} \ge \frac{r_1}{n}, \dots, W_{n, \bm u,d} \ge\frac{r_d}{n}\mid\sigma(\Xc_n)\right)\\
&\qquad=\Pr\left(W_{n, \bm u,1} > \frac{r_1-1}{n}, \dots, W_{n, \bm u,d} > \frac{r_d-1}{n}\mid\sigma(\Xc_n)\right)\\
&\qquad=D_n\left(\bar\Wc_{u_1}^{(n)}\left(\frac{r_1-1}{n}\right),\dots,\bar\Wc_{u_d}^{(n)}\left(\frac{r_d-1}{n}\right)\right)
=D_n\left(G_{r_1}^{(n)}(u_1),\dots,G_{r_d}^{(n)}(u_d)\right),
\end{align*}
where the last equality follows from the fact that $G_r^{(n)}(u)=\bar\Wc_u^{(n)}((r-1)/n)$ for all $u \in [0,1]$ and $r \in [n]$, itself a consequence of~\eqref{eq:Grsurv}. Therefore,
\begin{align*}
\Ex\left[C_n(\bm W_{n,\bm u})\mid\sigma(\Xc_n)\right]
&=\frac1n\sum_{i=1}^n\Ex\left[\prod_{j=1}^d\1\left(\frac{R_{n,ij}}n\le W_{n,\bm u, j} \right)\mid\sigma(\Xc_n)\right]\\
&=\frac1n\sum_{i=1}^n\Pr\left(W_{n,\bm u, 1} \ge\frac{R_{n,i1}}n, \dots, W_{n,\bm u, d} \ge\frac{R_{n,id}}n\mid\sigma(\Xc_n)\right)\\
&=\frac1n\sum_{i=1}^nD_n\left(G_{R_{n,i1}}^{(n)}(u_1),\dots,G_{R_{n,id}}^{(n)}(u_d)\right)=\CnDnGn(\bm u).
\end{align*}
\end{proof}

\section{Proofs of Section~\ref{sec:tc}}
\label{proofs:tc}

\begin{proof}[Proof of Lemma~\ref{lem:coord:inf}]
  Fix $\bm x \in \Eb_d$. From Definition~\ref{defn:ltc}, our conventions in~\eqref{eq:conventions}, and~\eqref{eq:Kmarg}, 
  $$
  \Ltc_E(\bm x) = \lim_{t \downarrow 0} \frac{E(t\bm x)}{t} =  \lim_{t \downarrow 0} \frac{E \bigl((t \bm x) \wedge \1 \bigr)}{t} =  \lim_{t \downarrow 0} \frac{E^{(I(\bm x))} \left( (tx_j)_{j\in I(\bm x)} \right)}{t} = \Ltc_E^{(I(\bm x))}\left((x_j)_{j\in I(\bm x)}\right),
  $$
  since for all sufficiently small $t >0$ we have $(t \bm x) \wedge \1 = ((tx_j)_{j\in I(\bm x)})^{(I(\bm x))}$. The verification of~\eqref{eq:Utc:Ix} is similar.
\end{proof}

\begin{proof}[Proof of Theorem~\ref{thm:ltc:CnDnGn}]
Under Conditions~\ref{cond:marg} and~\ref{cond:unif}, we know from Corollary~\ref{cor:copula} that $\CnDnGn$ is a copula, so that investigating the existence of its lower tail copula is meaningful.

Fix $\bm x\in\Eb_d$. From~\eqref{eq:CnDnGn} and the conventions in~\eqref{eq:conventions}, for any $t>0$,
\begin{equation}
\label{eq:equal:nolim}
t^{-1}\CnDnGn(t\bm x)=\frac1n\sum_{i=1}^nt^{-1}D_n\left(G_{R_{n,i1}}^{(n)}((tx_1)\wedge1),\dots,G_{R_{n,id}}^{(n)}((tx_d)\wedge1)\right).
\end{equation}

If $x_j=0$ for some $j\in[d]$, then $G_r^{(n)}(0)=0$ for every $r\in[n]$ by Condition~\ref{cond:unif}. Hence, for any $t>0$, $t^{-1}\CnDnGn(t\bm x)=0$,  since every summand in~\eqref{eq:equal:nolim} has a zero argument and $D_n$ is a copula. Moreover, $\Ltc_{D_n}(\lambda_{R_{n,i1}}^{(n)}x_1,\dots,\lambda_{R_{n,id}}^{(n)}x_d)=0$ for every $i\in[n]$, since the same $j$th argument is zero. Thus~\eqref{eq:ltc:CnDnGn} holds in this case.

Assume henceforth that $x_j>0$ for every $j\in I(\bm x)$, where $I$ is defined in~\eqref{eq:Ix}, and fix $\bm r=(r_1,\dots,r_d)\in[n]^d$. For all sufficiently small $t>0$, $(tx_j)\wedge1=tx_j$ for $j\in I(\bm x)$, while $(tx_j)\wedge1=1$ for $j\notin I(\bm x)$. Since $G_r^{(n)}(1)=1$ for every $r\in[n]$, it follows that
$$
D_n\left(G_{r_1}^{(n)}((tx_1)\wedge1),\dots,G_{r_d}^{(n)}((tx_d)\wedge1)\right)=D_n^{(I(\bm x))}\left(\left(G_{r_j}^{(n)}(tx_j)\right)_{j\in I(\bm x)}\right).
$$

Similarly, using the conventions in~\eqref{eq:conventions}, for all sufficiently small $t>0$,
$$
D_n\left(\lambda_{r_1}^{(n)}tx_1,\dots,\lambda_{r_d}^{(n)}tx_d\right)=D_n^{(I(\bm x))}\left(\left(\lambda_{r_j}^{(n)}tx_j\right)_{j\in I(\bm x)}\right).
$$

On one hand, since every copula is Lipschitz continuous,
\begin{align}
&\left|\frac{D_n^{(I(\bm x))}\left(\left(G_{r_j}^{(n)}(tx_j)\right)_{j\in I(\bm x)}\right)}{t}-\frac{D_n^{(I(\bm x))}\left(\left(\lambda_{r_j}^{(n)}tx_j\right)_{j\in I(\bm x)}\right)}{t}\right| \nonumber\\
&\qquad\le\sum_{j\in I(\bm x)}\frac{\left|G_{r_j}^{(n)}(tx_j)-\lambda_{r_j}^{(n)}tx_j\right|}{t}
=\sum_{j\in I(\bm x)}x_j\left|\frac{G_{r_j}^{(n)}(tx_j)}{tx_j}-\lambda_{r_j}^{(n)}\right|\longrightarrow0
\label{eq:lip:stuff}
\end{align}
as $t\downarrow0$, by Condition~\ref{cond:lts}. On the other hand, since $\Ltc_{D_n}$ exists, so does the lower tail copula of every margin of $D_n$, and Lemma~\ref{lem:coord:inf} gives
$$
\lim_{t\downarrow0}t^{-1}D_n^{(I(\bm x))}\left(\left(\lambda_{r_j}^{(n)}tx_j\right)_{j\in I(\bm x)}\right)
=\Ltc_{D_n}^{(I(\bm x))}\left(\left(\lambda_{r_j}^{(n)}x_j\right)_{j\in I(\bm x)}\right)
=\Ltc_{D_n}\left(\lambda_{r_1}^{(n)}x_1,\dots,\lambda_{r_d}^{(n)}x_d\right).
$$
Together with~\eqref{eq:lip:stuff}, this proves that
$$
\lim_{t\downarrow0}t^{-1}D_n\left(G_{r_1}^{(n)}((tx_1)\wedge1),\dots,G_{r_d}^{(n)}((tx_d)\wedge1)\right)
=\Ltc_{D_n}\left(\lambda_{r_1}^{(n)}x_1,\dots,\lambda_{r_d}^{(n)}x_d\right).
$$

The previous identity holds in particular with $\bm r=(R_{n,i1},\dots,R_{n,id})$, for all $i\in[n]$. Finally, letting $t \downarrow 0$ in~\eqref{eq:equal:nolim} 
  yields \eqref{eq:ltc:CnDnGn}.
\end{proof}

\begin{proof}[Proof of Proposition~\ref{prop:barCnDnGn}]
From Proposition~\ref{prop:mixture}, $\CnDnGn$ can be written as the mixture~\eqref{eq:mixture}. For any $i \in [n]$, let $\mu_{n,i}$ denote the probability measure associated with $H_{n,i}$. Since $\CnDnGn$ is the equally weighted mixture of the $H_{n,i}$, its associated probability measure is $\mu_n = \frac1n \sum_{i=1}^n \mu_{n,i}$. Furthermore, under Conditions~\ref{cond:marg} and~\ref{cond:unif}, we have from Corollary~\ref{cor:copula} that $\CnDnGn$ is a copula. It is then well-known \citep[see, e.g.,][Proposition 2.5.2]{HofKojMaeYan18} that, for any $\bm u \in [0,1]^d$,
\begin{align*}
  \barCnDnGn(\bm u) =\mu_n\left(\prod_{j=1}^d[1-u_j,1]\right) =\mu_n\left(\prod_{j=1}^d(1-u_j,1]\right)
\end{align*}
so that
\begin{equation}
\label{eq:survival-mixture}
\barCnDnGn(\bm u)=\frac1n\sum_{i=1}^n\mu_{n,i}\left(\prod_{j=1}^d(1-u_j,1]\right).
\end{equation}
Fix $i \in [n]$ and recall from~\eqref{eq:Hni} that the d.f.\ $H_{n,i}$ has copula $D_n$ and univariate margins $G_{R_{n,i1}}^{(n)},\dots,G_{R_{n,id}}^{(n)}$ (which, under Conditions~\ref{cond:marg} and~\ref{cond:unif}, are continuous by Proposition~\ref{prop:cont}). Hence, $\bar D_n$ is the (unique) survival copula associated with $H_{n,i}$, and from Sklar's Theorem for survival functions \citep[see, e.g.,][Theorem 2.5.1]{HofKojMaeYan18}, for any $\bm x \in [0,1]^d$,
$$
\mu_{n,i}\left(\prod_{j=1}^d(x_j,1]\right)=\bar D_n\left(1-G_{R_{n,i1}}^{(n)}(x_1),\dots,1-G_{R_{n,id}}^{(n)}(x_d)\right).
$$
Taking $x_j=1-u_j$, $j\in[d]$, yields
\[
\mu_{n,i}\left(\prod_{j=1}^d(1-u_j,1]\right)=\bar D_n\left(1-G_{R_{n,i1}}^{(n)}(1-u_1),\dots,1-G_{R_{n,id}}^{(n)}(1-u_d)\right).
\]
Substituting this identity into \eqref{eq:survival-mixture} gives~\eqref{eq:barCnDnGn}.
\end{proof}

\begin{proof}[Proof of Proposition~\ref{prop:barCnDnGntilde}]
  From Condition~\ref{cond:marg} and Proposition~\ref{prop:cont}, for any $r \in [n]$, $G_r^{(n)}$ is a continuous d.f.\ whose support is included in $[0,1]$. This implies that, for any $r \in [n]$, $G_r^{(n)}(0) = 0$ and $G_r^{(n)}(1) = 1$. It follows that, for any $r \in [n]$, $\tilde G_r^{(n)}$ defined via~\eqref{eq:reflected} is a continuous d.f.\  whose support is included in $[0,1]$.  Furthermore, by Condition~\ref{cond:marg}, for any $i \in [n-1]$ and $u \in [0,1]$, $G_i^{(n)}(1 - u) \ge G_{i+1}^{(n)}(1 - u) \iff \tilde G_i^{(n)}(u) \le \tilde G_{i+1}^{(n)}(u)$, which implies that $\tildeGn_\leftarrow = \big( \tilde G_{n + 1 -r}^{(n)} \big)_{r\in[n]}$ satisfies Condition~\ref{cond:marg}. Finally, using Condition~\ref{cond:unif}, for any $u \in [0,1]$,
\begin{align*}
\frac1n\sum_{r=1}^n \tilde G_r^{(n)}(u) = \frac1n\sum_{r=1}^n\left( 1-G_{n+1-r}^{(n)}(1-u) \right) = 1-\frac1n\sum_{s=1}^n G_s^{(n)}(1-u) = 1-(1-u) = u
\end{align*}
so that $\tildeGn_\leftarrow$ also satisfies Condition~\ref{cond:unif}.

It remains to verify that $\barCnDnGn = C_{-n}^{\sss{\bar D_n, \tildeGn_\leftarrow}}$. Starting from \eqref{eq:barCnDnGn}, we have, for any $\bm u \in [0,1]^d$,
\begin{align*}
  \barCnDnGn(\bm u) &= \frac1n\sum_{i=1}^n\bar D_n\left(1-G_{R_{n,i1}}^{(n)}(1-u_1),\dots,1-G_{R_{n,id}}^{(n)}(1-u_d)\right) \\
                    &= \frac1n \sum_{i=1}^n \bar D_n\left( \tilde G_{R_{n,i1}}^{(n)}(u_1),\dots, \tilde G_{R_{n,id}}^{(n)}(u_d) \right) \\
                    &= \frac1n \sum_{i=1}^n \bar D_n\left( \tilde G_{n +1 - R_{-n,i1}}^{(n)}(u_1),\dots, \tilde G_{n + 1 - R_{-n,id}}^{(n)}(u_d) \right) = C_{-n}^{\sss{\bar D_n, \tildeGn_\leftarrow}}(\bm u).
\end{align*}
\end{proof}

\begin{lem}
  \label{lem:tilde:scaling}
 Let $\Gn$ satisfy Conditions~\ref{cond:marg} and~\ref{cond:unif}. Then $\Gn$ satisfies Condition~\ref{cond:uts} if and only if $\tildeGn_\leftarrow$ satisfies Condition~\ref{cond:lts} with the lower tail scaling coefficients $(\upsilon_{n+1-r}^{(n)})_{r \in [n]}$.
\end{lem}

\begin{proof}
  Since $\Gn$ satisfies Conditions~\ref{cond:marg} and~\ref{cond:unif}, by Proposition~\ref{prop:cont}, for any $r \in [n]$, $G_r^{(n)}$ is a continuous d.f.\ and it is meaningful to consider $\tilde G_r^{(n)}$. 
  Fix $r \in [n]$. We have
  $$
  \lim_{u \downarrow 0} \frac{1-G_{n+1-r}^{(n)}(1-u)}{u} = \upsilon_{n+1-r}^{(n)} \iff \lim_{u \downarrow 0} \frac{\tilde G_{n+1-r}^{(n)}(u)}{u} = \upsilon_{n+1-r}^{(n)}.
  $$
\end{proof}

\begin{proof}[Proof of Corollary~\ref{cor:utc:CnDnGn}]
  Under Conditions~\ref{cond:marg} and~\ref{cond:unif}, we know from Corollary~\ref{cor:copula} that $\CnDnGn$ is a copula so that investigating the existence of its upper tail copula is meaningful.

  Since the upper tail copula $\Utc_{D_n}$ of $D_n$ exists, by Definition~\ref{defn:utc}, the lower tail copula $\Ltc_{\bar D_n}$ of $\bar D_n$ exists and satisfies $\Ltc_{\bar D_n} = \Utc_{D_n}$. Moreover, by Lemma~\ref{lem:tilde:scaling}, $\tildeGn_\leftarrow$ satisfies Condition~\ref{cond:lts} with the lower tail scaling coefficients $(\upsilon_{n+1-r}^{(n)})_{r \in [n]}$. We can thus apply Theorem~\ref{thm:ltc:CnDnGn} to obtain that the lower tail copula of $C_{-n}^{\sss{\bar D_n,\tildeGn_\leftarrow}}$ exists and is given, for any $\bm x\in \Eb_d$, by
  \begin{align*}
    \Ltc_{C_{-n}^{\sss{\bar D_n,\tildeGn_\leftarrow}}}(\bm x) &= \frac{1}{n} \sum_{i=1}^n \Ltc_{\bar D_n}\left(\upsilon_{n + 1 - R_{-n,i1}}^{(n)} x_1, \dots, \upsilon_{n + 1 - R_{-n,id}}^{(n)} x_d \right), \\
                                          &= \frac{1}{n} \sum_{i=1}^n \Utc_{D_n}\left(\upsilon_{R_{n,i1}}^{(n)} x_1, \dots, \upsilon_{R_{n,id}}^{(n)} x_d \right).
  \end{align*}
  By Proposition~\ref{prop:barCnDnGntilde}, $\barCnDnGn = C_{-n}^{\sss{\bar D_n,\tildeGn_\leftarrow}}$, which implies that the lower tail copula $\Ltc_{\barCnDnGn}$ of $\barCnDnGn$ exists. Thus, by Definition~\ref{defn:utc}, the upper tail copula of $\CnDnGn$ exists and is given by $\Utc_{\CnDnGn} = \Ltc_{\barCnDnGn} = \Ltc_{C_{-n}^{\sss{\bar D_n,\tildeGn_\leftarrow}}}$.
\end{proof}

\begin{proof}[Proof of Proposition~\ref{prop:sym:w}]
   Assume that, for any $i \in \{0,\dots,n\}$ and $u \in [0,1]$, $w_u^{(n)}(i/n) = w_{1 - u}^{(n)}(1 - i/n)$. Then, from~\eqref{eq:Grsurv}, for any $r \in [n]$ and $u \in [0,1]$ 
\begin{multline*}
  G_r^{(n)}(u) = \sum_{i=r}^n  w_u^{(n)} \left( \frac{i}{n} \right) = \sum_{i=r}^n  w_{1 - u}^{(n)} \left( \frac{n - i}{n} \right) = \sum_{k=0}^{n-r}  w_{1 - u}^{(n)} \left( \frac{k}{n} \right) \\ = 1 - \sum_{k=n-r+1}^{n}  w_{1 - u}^{(n)} \left( \frac{k}{n} \right) = 1 - G_{n+1-r}^{(n)}(1-u),
\end{multline*}
which proves that $\Gn$ satisfies Condition~\ref{cond:sym}.

Assume now $\Gn$ satisfies Condition~\ref{cond:sym}. Then, from~\eqref{eq:pin} and~\eqref{eq:wun}, for any $u \in [0,1]$,
$$
  w_u^{(n)}(0) = p_0^{(n)}(u) = 1 - G_1^{(n)}(u) = G_n^{(n)}(1 - u) = p_n^{(n)}(1 - u) = w_{1-u}^{(n)}(1).
$$
Substituting $u$ with $1-u$ in the above centered display additionally gives $w_{u}^{(n)}(1)  = w_{1-u}^{(n)}(0)$. Similarly, for any $i \in [n-1]$ and $u \in [0,1]$,
$$
w_u^{(n)} \left( \frac i n \right) = G_i^{(n)}(u) - G_{i+1}^{(n)}(u) = G_{n-i}^{(n)}(1 - u) - G_{n-i+1}^{(n)}(1 - u) = w_{1-u}^{(n)} \left( \frac{n-i}{n} \right).
$$
Hence, for any $i \in \{0,\dots,n\}$ and $u \in [0,1]$, $w^{(n)}_u(i/n) = w^{(n)}_{1 - u}(1 - i/n)$.
\end{proof}

\begin{proof}[Proof of Corollary~\ref{cor:Bn:rho:sym}]
  As discussed in Sections~\ref{sec:bin} and~\ref{sec:bb}, respectively, the families of p.m.f.s $(b_u^{(n)})_{u \in [0,1]}$ and $(b_{\rho,u}^{(n)})_{u \in [0,1]}$ defined in~\eqref{eq:bun} and~\eqref{eq:brhoun}, respectively, satisfy the first two assumptions of Corollary~\ref{cor:w:sym}. It is also easy to verify that they satisfy the third one. The result is then an immediate consequence of Corollary~\ref{cor:w:sym}.
\end{proof}

\begin{proof}[Proof of Corollary~\ref{cor:tss}]
  Under Condition~\ref{cond:sym}, Condition~\ref{cond:lts} can be rewritten as follows: for any $r \in [n]$, there exists a constant $\lambda_r^{(n)}$, 
  $$
  \lim_{u \downarrow 0} \frac{1-G_{n+1-r}^{(n)}(1-u)}{u} = \lambda_r^{(n)}.
  $$
This is equivalent to saying that Condition~\ref{cond:uts} holds with $\upsilon_r^{(n)} = \lambda_{n+1-r}^{(n)}$, $r\in[n]$.
\end{proof}

\begin{proof}[Proof of Lemma~\ref{lem:pm:lts}]
Assume that Condition~\ref{cond:dps} holds. Using~\eqref{eq:Gr:tildew} and~\eqref{eq:dps}, for any $r \in [n]$,
$$
\lim_{u \downarrow 0} \frac{G_r^{(n)}(u)}{u} = \sum_{i=r}^n \lim_{u \downarrow 0} u^{-1} \tilde w_u^{(n)}\left(\frac{i}{n}\right) = \sum_{i=r}^n a_i^{(n)},
$$
so that Condition~\ref{cond:lts} holds with the $\lambda_r^{(n)}$ as in~\eqref{eq:lambda-from-pointmasses}. Conversely, assume that Condition~\ref{cond:lts} holds. Then, by~\eqref{eq:diff:tilde:G}, for $r \in [n-1]$,
$$
\lim_{u \downarrow 0} u^{-1} \tilde w_u^{(n)}\left(\frac{r}{n}\right) = \lim_{u \downarrow 0} u^{-1} G_r^{(n)}(u) - \lim_{u \downarrow 0} u^{-1} G_{r+1}^{(n)}(u) = \lambda_r^{(n)} - \lambda_{r+1}^{(n)}.
$$
Similarly, $\lim_{u \downarrow 0} u^{-1} \tilde w_u^{(n)}(1) = \lim_{u \downarrow 0} u^{-1} G_n^{(n)}(u) = \lambda_n^{(n)}$. Hence, Condition~\ref{cond:dps} holds with the $a_r^{(n)}$ as in~\eqref{eq:pointmasses-from-lambda}.
\end{proof}

\begin{proof}[Proof of Proposition~\ref{prop:bts}]
   Recall that $\Bn = \big( F_r^{(n)} \big)_{r \in [n]}$, where $F_r^{(n)}$ is defined in \eqref{eq:Fr:binom}, that is, $F_r^{(n)}$ is constructed via~\eqref{eq:Gr:tildew} using $b_u^{(n)}$ in~\eqref{eq:bun}. 
   Next, notice that the family $(b_u^{(n)})_{u \in [0,1]}$ defined in~\eqref{eq:bun} satisfies Condition~\ref{cond:dps} with $a_1^{(n)}=n$ and $a_r^{(n)}=0$, $r \in \{2,\dots,n\}$. Indeed, for $r = 1$, $\lim_{u \downarrow 0} u^{-1} b_u^{(n)}(1/n)=\lim_{u \downarrow 0} n(1-u)^{n-1} = n$, while, for any $r\in \{2,\dots,n\}$, $\lim_{u \downarrow 0} u^{-1} b_u^{(n)}\left(\frac rn\right) = \lim_{u \downarrow 0}  \binom nr u^{r-1}(1-u)^{n-r} = 0$. The fact that $\Bn$ satisfies Condition~\ref{cond:lts} with the $\lambda_r^{(n)}$ in~\eqref{eq:bin-lambda} is then an immediate consequence of Lemma~\ref{lem:pm:lts}. From Corollary~\ref{cor:Bn:rho:sym}, we also have that $\Bn$ satisfies Condition~\ref{cond:sym}. The fact that $\Bn$ satisfies Condition~\ref{cond:uts} with the $\upsilon_r^{(n)}$ in~\eqref{eq:binomial-upsilon} is then a mere consequence of Corollary~\ref{cor:tss}.
\end{proof}

\begin{proof}[Proof of Proposition~\ref{prop:bbts}]
  Fix $\rho\in(1,n)$ and let us verify that $(b_{\rho,u}^{(n)})_{u \in [0,1]}$ satisfies Condition~\ref{cond:dps} with
\begin{equation}
\label{eq:bb:ar}
a_{\rho,r}^{(n)} = c_\rho\binom nr B\left(r,n-r+c_\rho\right),\qquad r\in[n].
\end{equation}
Fix $r \in [n]$. We have
$$
  \lim_{u \downarrow 0} u^{-1} b_{\rho,u}^{(n)} \left( \frac{r}{n} \right) =  \lim_{u \downarrow 0} u^{-1}  \binom nr\frac{B\left(r+c_\rho u,n-r+c_\rho(1-u)\right)}{B\left(c_\rho u,c_\rho(1-u)\right)}
$$
provided the limits exist. Since $c_\rho>0$, continuity of the Beta function on $(0,\infty)^2$ yields
$$
\lim_{u \downarrow 0} B\big(r+c_\rho u,n-r+c_\rho(1-u)\big) =  B(r,n-r+c_\rho).
$$
Furthermore, using the expression of the Beta function in terms of the Gamma function~$\Gamma$, 
$$
\lim_{u \downarrow 0} \frac{1}{u B\left(c_\rho u,c_\rho(1-u)\right)} = \lim_{u \downarrow 0}\frac{\Gamma(c_\rho)}{u \Gamma(c_\rho u)\Gamma \big(c_\rho(1-u)\big)} = \lim_{u \downarrow 0}\frac{1}{u \Gamma(c_\rho u)} = c_\rho,
$$
since $\Gamma$ is continuous on $(0,\infty)$ and $\lim_{x \downarrow 0} x \Gamma(x) = 1$. Combining the two previous centered displays, we obtain that $\lim_{u \downarrow 0} u^{-1} b_{\rho,u}^{(n)} \left( \frac{r}{n} \right) = a_{\rho,r}^{(n)}$, where $a_{\rho,r}^{(n)}$ is given in~\eqref{eq:bb:ar}.

The fact that $\Bn_\rho$ satisfies Condition~\ref{cond:lts} with the $\lambda_{\rho,r}^{(n)}$ in~\eqref{eq:bb:lambda} is then an immediate consequence of Lemma~\ref{lem:pm:lts}. Furthermore, from Corollary~\ref{cor:Bn:rho:sym}, we know that $\Bn_\rho$ satisfies Condition~\ref{cond:sym}. The fact that $\Bn_\rho$ satisfies Condition~\ref{cond:uts} with $\upsilon_{\rho,r}^{(n)} = \lambda_{\rho,n+1-r}^{(n)}$ is then a mere consequence of Corollary~\ref{cor:tss}. Finally, the last claim merely follows from the fact that, for any $r \in [n]$, $a_{\rho,r}^{(n)}$ in~\eqref{eq:bb:ar} is strictly positive.
\end{proof}

\begin{proof}[Proof of Corollary~\ref{cor:tc:CnDnBin}]
  We know from Section~\ref{sec:bin} that the family $\Bn$ satisfies Conditions~\ref{cond:marg} and~\ref{cond:unif}. The fact that it also satisfies Condition~\ref{cond:lts} follows from Proposition~\ref{prop:bts}. Hence, provided the lower tail copula of $D_n$ exists, we can apply Theorem~\ref{thm:ltc:CnDnGn} to obtain the lower tail copula of $\CnDnBin$. By~\eqref{eq:bin-lambda}, the only positive lower tail scaling coefficient is $\lambda_1^{(n)} = n$. Fix $\bm x \in \Eb_d$. In the expression of $\Ltc_{\CnDnBin}(\bm x)$ given generically by~\eqref{eq:ltc:CnDnGn}, a summand indexed by $i$ therefore vanishes as soon as $R_{n,ij}>1$ for some $j\in I(\bm x)$ because the corresponding $j$th argument of $\Ltc_{D_n}$ is zero. Hence, only the summands $i$ such that $R_{n,ij} = 1$, $j\in I(\bm x)$, contribute, and there are $n \Cn^{(I(\bm x))}(1/n, \dots, 1/n)$ such summands. For each of them, the finite arguments of $\Ltc_{D_n}$ are equal to $nx_j$, $j\in I(\bm x)$. From Lemma~\ref{lem:coord:inf} and the $1$-homogeneity of tail copulas (see~\eqref{eq:ltc:1hom}),
$$
\Ltc_{D_n}\left((nx_j)_{j\in I(\bm x)},(\infty)_{j\notin I(\bm x)}\right) = \Ltc_{D_n}^{(I(\bm x))} \left((nx_j)_{j\in I(\bm x)}\right) = n \Ltc_{D_n}^{(I(\bm x))} \left((x_j)_{j\in I(\bm x)}\right) = n\Ltc_{D_n}(\bm x).
$$
Multiplication by the factor $1/n$ yields~\eqref{eq:ltc:CnDnBin}.

Assume now that the upper tail copula of $D_n$ exists. To prove~\eqref{eq:utc:CnDnBin}, we can use the fact that, from Corollary~\ref{cor:Bn:rho:sym}, the family $\Bn$ satisfies Condition~\ref{cond:sym}. This allows us to start from Corollary~\ref{cor:utc:CnDnGn:sym} from which we have that $\Utc_{\CnDnBin} = \Ltc_{C_{-n}^{\sss{\bar D_n,\Bn}}}$. Expression~\eqref{eq:utc:CnDnBin} then merely follows~\eqref{eq:ltc:CnDnBin} and the fact $\Utc_{D_n} = \Ltc_{\bar D_n}$ by Definition~\ref{defn:utc}.
\end{proof}


\bibliographystyle{chicago}
\bibliography{biblio}

\end{document}